\documentclass[a4paper]{article}
\usepackage[a4paper,margin=3cm]{geometry}
\usepackage{graphicx} 
\usepackage{float}
\usepackage{latexsym,amsfonts,amsmath,amssymb,amsthm}
\usepackage{bbm}
\usepackage{xcolor}
\usepackage{hyperref}
\usepackage{booktabs}
\usepackage{makecell}
\definecolor{linkclr}{cmyk}{0.973,0.957,0,0.04}
\usepackage{cite}

\usepackage{authblk}

\usepackage{url}
\hypersetup{%
        colorlinks,
        breaklinks=true,
        plainpages=false,%
        citecolor=linkclr,
        linkcolor=linkclr,
        urlcolor=linkclr,
        bookmarksopen=true,%
        bookmarksnumbered=true,
        bookmarksdepth=8,
        unicode=true,%
        pdfpagelayout={SinglePage},pdffitwindow=true}%
        
\newtheorem{theorem}{Theorem}

\newtheorem{property}{Property}

\usepackage{comment}
\newtheorem{lemma}{Lemma}
\newtheorem{model}{Model}
\usepackage{mathtools}

\newcommand\abs[1]{\lvert#1\rvert}
\newcommand\relu{\mathrm{ReLU}}
\newcommand\sign{\mathrm{sign}}
\newcommand\fl{\mathrm{fl}}
\newcommand\op{\text{ op }}
\newcommand\err{\mathrm{err}}
\newcommand\cov{\mathrm{cov}}
\newcommand\EE{\mathbb{E}}

\newcommand\PP{\mathbb{P}}
\newcommand\RR{\mathbb{R}}
\newcommand\VV{\mathbb{V}}

\newcommand\ba{\mathbf{a}}

\newcommand\bd{\mathbf{d}}
\newcommand\bw{\mathbf{w}}
\newcommand\bx{\mathbf{x}}
\newcommand\by{\mathbf{y}}

\newcommand\EEx{\mathbb{E}_{x}}
\newcommand\EEd{\mathbb{E}_{\delta}}
\newcommand\EEdx{\mathbb{E}_{\delta,x}}

\newcommand{\bigO}{\mathcal{O}}

\newcommand{\floor}[1]{{\lfloor #1\rfloor}}
\newcommand{\ceil}[1]{{\lceil #1\rceil}}

\title{Large Scale, Low Precision Neural Networks Can Be Exact in Expectation}

\author[1]{Th\'eo Beuzeville}
\author[2]{Jonas Latz}
\author[1]{Desmond J. Higham}
\affil[1]{University of Edinburgh and Maxwell Institute,  Edinburgh EH9 3FD}
\affil[2]{University of Manchester, Manchester M13 9PL}

\date{\today}

\begin{document}

\maketitle

\begin{center}
\end{center}

\begin{abstract}
We study the implementation of artificial neural networks under a form of stochastic rounding. We derive practical conditions under which 
the floating-point output is exact in expectation. This provides, for the first time,
the possibility of theoretically justifying the use 
of extremely low precision arithmetic (e.g., three decimal digits) with 
large scale (e.g., trillion parameter) models.
We also provide upper bounds for the standard deviation arising in these computations, allowing further positive conclusions to be drawn.
The analysis is backed up with computational experiments.
\end{abstract}


\section{Motivation and Introduction}

A general trend in data science and artificial intelligence is to perform 
larger scale computations with lower precision
floating-point accuracy~\cite{Lai2026Comprehensive}.
With the default round-to-nearest mode in 
IEEE standard floating-point arithmetic, a traditional deterministic worst-case analysis typically leads to an error bound proportional to 
$nu$, 
where $n$ is the number of floating-point operations and $u$ is the unit roundoff~\cite{high:ASNA2}.
For current large scale AI systems, $n$ can be as large as ${10}^{12}$~\cite{xiao2025densing}. With a low precision format, such as Google's \texttt{bfloat16}, $u$ can be larger than $ {10}^{-3}$~\cite{doi:10.1137/20M1334796}. 
In such cases, an error bound proportional 
to $nu \gtrapprox {10}^{9}$ does not provide a 
meaningful justification of the accuracy of the computation.
When reasonable probabilistic assumptions 
are made about the nature of the floating point error accumulation, an error bound of the form $\sqrt{n}u$ can 
be derived~\cite{doi:10.1137/20M1334796,Higham2019,Castro2025,10.1098/rsos.211631,doi:10.1137/22M1510819}. However, reducing
$nu \gtrapprox {10}^{9}$ to 
$\sqrt{n} u \gtrapprox {10}^{3}$ is still not sufficient to provide a useful bound.

This gap between \emph{what is being computed in practice and what can be theoretically justified} provides the motivation for our work. Our aim is to derive a useful, positive result in the case of artificial neural networks, for realistic problem sizes and floating-point precisions. In order to make progress, we assume that a stochastic version of floating-point rounding is used.
This allows us to show that there are realistic circumstances where the computed output is \emph{exact in expectation}, and 
we also provide bounds on the standard deviation.
A result under stochastic rounding may be viewed as an idealised approximation to 
the performance of standard floating-point computation. 
However, there is also growing interest in the 
practical 
implementation of stochastic rounding, with a variety of systems being available in hardware and software~\cite{AMFFM25,elarar2026newstochasticroundingsurvey}. Hence, our analysis also highlights the potential benefits of stochastic rounding in the neural network setting, in terms of guaranteed, validated behaviour. 
Given the increasing use of AI in 
safety-critical settings~\cite{Rajan2026Safe}, and its accompanying impact on regulations and policymaking~\cite{baldwinmcdonald2026onlinesafety,kolda2026safe}, we believe that our findings may be relevant to a broad range of communities in academia and beyond.

The manuscript is organised as follows.
Section~\ref{sec:stochastic-recap} gives a brief overview of stochastic rounding and 
its known properties for 
operations on deterministic inputs.
As preparation for our analysis of neural networks, 
in section~\ref{sec:stochastic-random-inputs} we show how these results can be extended to the case where inputs are random variables and we present experimental results that validate these findings. The two main sections of this document are section~\ref{sec:true-expected-value}, where we establish conditions under which an artificial neural network using stochastic rounding is exact in expectation, and section~\ref{sec:variance}, where we obtain a bound on the standard deviation of this output. In section~\ref{sec:expe-neural-networks} we present experimental results on random and trained neural networks which enable us to demonstrate the relevance of our theoretical findings.

The main contributions of this work are:
\begin{itemize}
\item We demonstrate how results on the expected value and standard deviation of an inner product performed under stochastic rounding can be extended to the case where the input is a random variable.
\item We provide a condition on the neural network parameters and input which ensures that the computed output will be true in expectation.
\item We establish a bound on the corresponding standard deviation.
\item We present experimental results that confirm our theoretical findings.
\end{itemize}

\section{Stochastic Rounding}
\label{sec:stochastic-recap}
Stochastic rounding has been the subject of growing interest for the past few years.
Whereas the default rounding mode in IEEE standard floating-point arithmetic is a deterministic round-to-nearest, stochastic rounding randomly rounds to one of the two nearest representable values with a probability that decreases as the relative distance from the number to round increases. This added randomness comes with important benefits; first, as~\cite{doi:10.1137/20M1334796} showed, the errors produced by computations under stochastic rounding are mean-independent and therefore typically produce worst-case error bounds proportional to $\sqrt{n}u$, where $n$ is the number of elementary operations performed and $u$ is the unit roundoff, instead of $nu$ when using round to nearest. The extension of these probabilistic results to artificial neural networks is already subject to active ongoing research~\cite{Beuzeville2026,Riccietti2026,budzinskiy2026numericalstabilityanalysislarge}.
In this work, we evaluate how other properties of stochastic rounding can benefit artificial neural network computations. A notable property of stochastic rounding is that the expected value of a computed inner product is the exact inner product, and it has also been shown that the variance of this computation should not be larger than a factor of $nu^2$. The goal of this work is therefore to show that, under appropriate assumptions, the expected value of the computed output of an artificial neural network under stochastic rounding is indeed the true output, and give a bound on the standard deviation of this computed output. 

So far, stochastic rounding for deep neural networks has primarily attracted attention for the training phase; for example, \cite{DBLP:conf/iclr/ChmielBHBS23} demonstrates its benefits for effective neural network training using 4-bit matrix multiplication.
The work in \cite{chatelain2026stochasticroundinglowprecisiontransformer} recently showed empirically that stochastic rounding can benefit the inference phase for transformers, particularly on  feedforward network blocks.
We wish to examine rigorously the potential benefits of stochastic rounding in the inference
phase of a deep learning network. 

In the next subsection, we describe stochastic rounding and recall some key properties.
\subsection{Floating-Point Operations}
\label{subsec:flops}

We consider a finite set of floating-point numbers $F \subseteq \mathbb{R}$ and define the floor and ceil functions
$$
\floor{x} = \max\{f \in F: f \leq x\}, \qquad \qquad \ceil{x} = \min\{f \in F: f \geq x\},
$$
respectively. 
The standard floating-point computation model places a bound on the relative accuracy of basic operations, as follows.
\begin{model}[Standard model for floating-point computations]
\label{model:model-aritm}
\begin{equation}
    \mathrm{fl}(a \  \mathrm{op} \  b) = (a \  \mathrm{op} \  b)(1+\delta), \ \abs{\delta} \leq u, \ \mathrm{op} \in \{+,\  -,\  \times,\  /,\  \sqrt{}\}.
    \label{eq:model1}
\end{equation}
\end{model}
\noindent
Here, $u$ is the \emph{unit roundoff}, which gives an upper bound on the relative approximation error due to rounding. 

We study what is called \emph{mode 1 stochastic rounding} in~\cite{doi:10.1137/20M1334796}, which has the form 
$$
\fl(x) = \overline{x} = \begin{cases}
    \ceil{x},  &\text{with probability~} p =  \frac{{x} - \floor{x}}{\ceil{x}- \floor{x}}, \\
    \floor{x}, &\text{with probability~} q = 1 - p,
\end{cases}
$$
i.e., we round down or up with a probability 
that decreases affinely as the rounding distance increases. 
If the basic operations produce stochastically rounded versions of the
exact results, then the inequality (\ref{eq:model1}) in 
Model~\ref{model:model-aritm} is valid with a value of $u$ that is twice as large as the unit roundoff arising under 
the IEEE standard~\cite{doi:10.1137/20M1334796}.
However, despite this fundamental loss of precision, 
stochastic rounding offers several advantages over
round-to-nearest. 
In particular, the following result is 
shown in~\cite{doi:10.1137/20M1334796}.

\begin{property}[Probabilistic model of rounding errors]
\label{model:prob-theo}
    Let $\delta_1,\ldots,\delta_n$ represent the rounding errors arising through elementary operations using stochastic rounding. Then these quantities are random variables of mean zero with $\abs{\delta_k} \leq u$ such that $\mathbb{E}(\delta_{k+1} \mid \delta_1,\ldots,\delta_{k}) = \mathbb{E}(\delta_{k+1}) = 0$ for any $k=1,\ldots,n-1$.
\end{property}

In this work, we will use a bar to denote 
a quantity that has been computed under stochastic rounding. So for the inner product $\bw^T \bx$ of 
     $\bw, \bx \in \RR^{n}$, 
     the notation $\overline{\bw^T \bx}$ 
     represents the inner product computed under stochastic rounding, and to be concrete we assume that the computation was performed in the natural order without the use of 
     fused multiply and add. We will also use a hat notation to highlight a computed quantity, meaning that if $y = \bw^T \bx$ then $\widehat{y} = \overline{\bw^T \bx}$.

\subsection{Expectation of the Inner Product}

The mean independence behaviour in Property~\ref{model:prob-theo} was used in 
\cite[Lemma~6.1, Theorem~6.2]{doi:10.1137/20M1334796} to show the following results.

\begin{lemma}[]
\label{lemma:expectation-product-rouding}
    Let $\delta_1, \delta_2, \ldots, \delta_n$, represent the rounding errors obtained through elementary operations using stochastic rounding. Then 
    \begin{equation*}
        \EE \left(\prod\limits_{k=1}^{n}  (1 + \delta_k) \right) = 1.
    \end{equation*}
\end{lemma}

\begin{theorem}
\label{theorem:expectation-ps}
    Under stochastic rounding, given two deterministic vectors
     $\bw, \bx \in \RR^{n}$
    the computed inner product $\widehat{y} = \overline{\bw^T \bx}$ satisfies 
    $
        \mathbb{E}(\widehat{y}) = \mathbb{E}\left(\overline{ \bw^T \bx}\right) = \bw^T \bx
    $.
\end{theorem}
\subsection{Variance of the Inner Product}

Theorem~\ref{theorem:expectation-ps} shows that the inner product is calculated exactly, on average. To get a feel for the 
accuracy of a particular computation,
it is useful to bound the variance.
With the notation 
\begin{equation}
    \Psi_n = \prod\limits_{k=1}^{n}  (1 + \delta_k),
\label{eq:psindef}
\end{equation}
the authors in 
\cite[Lemma~3.1]{doi:10.1137/22M1510819}
 establish the variance bound 
$
    \mathbb{V}(\Psi_n) \leq \gamma_n(u^2)$,
where 
\begin{equation}
    \gamma_n(u^2) = (1+u^2)^n - 1 = nu^2 + \bigO(u^4).
    \label{eq:gvar}
\end{equation}
This leads to a bound on the variance of an inner product 
\cite[Theorem~3.2]{doi:10.1137/22M1510819}:
\begin{theorem}
\label{theorem:elarar}
    Under stochastic rounding, the computed inner product $\widehat{y} = \overline{\bw^T \bx}$ satisfies
    \begin{equation}
        \mathbb{V}(\widehat{y}) \leq 
        \left( | \bw|^T |\bx| \right)^2  \gamma_n(u^2).
        \label{eq:vb1}
    \end{equation}
\end{theorem}

In the case where $\bw^T \bx \neq 0$, we may write the bound (\ref{eq:vb1}) in Theorem~\ref{theorem:elarar} as
\[
 \mathbb{V}(\widehat{y}) \leq 
     \left(  \bw^T \bx \right)^2
        \kappa^2 \gamma_n(u^2),
\]
    where 
    $
    \kappa = | \bw|^T |\bx| /  |\bw^T \bx|
    $
    is the condition number associated with the inner product.
   
We note that, as in 
\cite{doi:10.1137/22M1510819},
the big-O term in (\ref{eq:gvar})
implicitly refers to the limit where $u \to 0$ for a fixed value of $n$.

For later use, we also introduce
\begin{equation}
    \widetilde{\gamma}_n(u) = \sqrt{\gamma_n(u^2)} = \sqrt{n}u + \bigO(u^2),
\end{equation}
and
\begin{equation}
    \widehat{\gamma}_n(\sqrt{u}) = ((1 + 6u^2 + 4u^3 + u^4)^n - 1)^\frac{1}{4} = (6n)^\frac{1}{4}\sqrt{u} + \bigO(u^\frac{3}{2}).
\end{equation}
Theorem~\ref{theorem:elarar} immediately gives 
a bound on the standard deviation of the form 
\[
\sigma(\widehat{y}) \leq 
  \left( | \bw|^T |\bx| \right)   \, \widetilde{\gamma}_n(u).
\]

\section{Inner Product with a Random Input}
\label{sec:stochastic-random-inputs}

The main goal of this work is to analyse how stochastic rounding affects computations through the layers of an artificial neural network. 
In this case, the arguments that are passed to a general layer are random variables---they are affected by stochastic rounding that has taken place at previous layers. 
Hence, in order to prepare for 
the full analysis, in this section we establish generalizations 
of Theorems~\ref{theorem:expectation-ps} and
\ref{theorem:elarar} that apply when one input vector is a random variable. We note that the new results may also be useful in other scenarios where 
randomized linear algebra is used.
To be concrete, we consider discrete-valued random 
variables, since this is the class that arises from 
stochastic rounding.
However, we note that the results extend readily to the case of continuous-valued random variables.

In this setting, we must allow for two sources of randomness. We will use the notation
$\EEd$, $\EEx$ and $\EEdx$ to denote expectation over the stochastic rounding, over the random input, and over both the stochastic rounding and random input, respectively.

\subsection{Expectation of a Randomized Inner Product}
\label{sec:expectation-inner-product}
We now extend Theorem~\ref{theorem:expectation-ps} to the case where $\bx \in \RR^{n}$ is a discrete-valued random variable. 

We start with the base case of operations on scalars. 
\begin{lemma}
\label{lemma:expectation-scalar-rdvar}
If $a \in \RR$ is a deterministic scalar and $x \in \RR$ is a discrete-valued random variable, then for
$\mathrm{op}\in \{+,-,\times\}$ we have 
$\EEdx(\overline{a \ \mathrm{op}\ x}) = a \ \mathrm{op}\  \EEx(x)$.
\end{lemma}
\begin{proof}
Let $\bd \in \RR^{k}$ denote the vector recording the possible values of $x$ with 
    \[
     \PP( x = d_j ) = p_j, \quad \text{~for~} 1 \le j \le k.
    \]
Let $c = a \op x$ and $\widehat{c} = \overline{a \op x}= (a \op x)(1 + \delta)$.
When $c \neq 0$, 
we have
$
\delta = ({\widehat{c} - c})/{c},
$
which means 
$$
\EEd(\delta | x = d_j) = p \left( \frac{\ceil{c} - c}{c} \right) + (1-p) \left(\frac{\floor{c} - c}{c}\right) = 0.
$$
When $c = 0$, the output is representable
in floating point, so we also have 
$\EEd(\delta | x = d_j) = 0$. 
Therefore $\EEd(\overline{a \op x}| x = d_j) = a \op d_j$.
Using the law of total expectation we then can write
$$
\EEdx(\overline{a \op x}) = \EEx(\EEd(\overline{a \op x} | x)) = \sum_{i=1}^{k} p_i \EEd(\overline{a \op x}| x = d_i) = \sum_{i=1}^{k} p_i(a \op d_i).
$$
Then for $\op\in \{+,-,\times\}$ we have
$$
\EEdx(\overline{a \op x}) = a \op \sum_{i=1}^{k} p_i d_i = a \op \EEx(x).
$$
\end{proof}
We can now turn to the vector case and establish following result. 
\begin{theorem}
\label{theorem:expected-value_aX}
If $\bx \in \RR^{n}$ is a discrete-valued random variable
and $\ba \in \RR^{n}$ is a deterministic vector, then 
$\EEdx(\overline{\ba^T \bx}) = \EEx(\ba^T \bx) = \ba^T \EEx(\bx)$. 
\end{theorem}
\begin{proof}
Using standard backward error analysis,
with $\varepsilon_{i} $
and 
$\delta_{j} $
representing the effect of stochastic rounding errors, 
we have
\begin{equation}
\label{eq:yhat}
\widehat{y} = \overline{\ba^T \bx} = \sum_{i=1}^{n} a_i x_i 
\psi_i,
\end{equation}
where 
\begin{equation}
\label{eq:psialtdef}
    \psi_i = \left(1+\varepsilon_{i}\right)\prod\limits_{j=\max(i,2)}^{n}\left(1+\delta_{j}\right).
\end{equation}
So   
$
\EEdx(\widehat{y}) = \sum_{i=1}^{n} a_i \EEdx\left( x_i \psi_i \right).
$
Using the law of total expectation, denoting by 
$\{\bd_k\}_{k =1}^{K}$ the list of all possible vector values of $\bx$, we have 
$
    \EEdx(\widehat{y}) = \sum_{i=1}^{n} a_i \EEx\left( \EEd\left( x_i \psi_i | \bx = \bd_k\right)\right). 
$
Since if $\bx$ is fixed, each of its components $x_i$ are fixed as well, we can write
$
  \EEdx(\widehat{y}) = \sum_{i=1}^{n} a_i \EEx\left( x_i\EEd\left(\psi_i| \bx = \bd_k\right)\right).
$
We know from Lemma 6.1 of~\cite{doi:10.1137/20M1334796} that 
$
\EEd\left( \psi_i| \bx = \bd_k \right) = 1,
$
therefore
$
\EEdx(\widehat{y}) = \sum_{i=1}^{n} a_i \EEx\left(x_i\right). 
$
Hence, 
$
\EEdx(\overline{\ba^T \bx}) = \ba^T \EEx(\bx).
$
\end{proof}

We note that this result reduces to Theorem~\ref{theorem:expectation-ps} when $\bx$ is deterministic.

\subsection{Standard Deviation of a Randomized Inner Product}
\label{sec:variance-inner-product}

To generalize 
 Theorem~\ref{theorem:elarar} to the case where 
 $\bx$ is random, we first derive some useful 
 intermediate results.
To proceed, we consider a random argument 
that takes bounded values. This is reasonable in our
context, where the randomness arises from 
 previous stochastic rounding on a problem that is initially deterministic. We also note that the boundedness assumption is only required in our analysis of standard deviation, not expectation.

\subsubsection{Bound on the Variance of $x^2$}

\begin{lemma}[Bound on the variance of $x^2$]
\label{lem:xsqbd}
    Let $x$ be a discrete scalar-valued random variable with bounded support.
    Let $\sigma(x)$ denote the standard deviation of $x$. Choose $k > 0$ such that $x \in [\EE(x)-k\sigma(x), \EE(x)+k\sigma(x)]$ almost surely. Then 
\begin{equation}
\VV(x^2) \leq \frac{(\abs{\EE(x)}+k\sigma(x))^4}{4}.
\label{eq:vbx2}
\end{equation}
\end{lemma}
\begin{proof}
Popoviciu's inequality on variances (see~\cite{BhatiaDavis2000})
states that, for a given random variable $y$ with upper bound $M$ and lower bound $m$, we have
$
\VV(y) \leq {(M-m)^2}/{4}.
$
Taking $ y = x^2$, with $m = 0$ and $M = (\abs{\EE(x)}+k\sigma(x))^2$, we then have 
(\ref{eq:vbx2}).
\end{proof}

\subsubsection{Bound on the Variance of $\Psi_n^2$}
Lemma 3.1 of~\cite{doi:10.1137/22M1510819} gives an upper bound for the variance of $\Psi_n$ in (\ref{eq:psindef}). We now adapt that proof to bound the variance of $\Psi_n^2$.
\begin{lemma}[Bound on the variance of $\Psi_n^2$]
\label{lem:psinsqbd}
Let $\delta_1, \delta_2, \ldots, \delta_n$, in that order, represent the random errors on elementary operations obtained from stochastic rounding. 
Then 
$\Psi_n$ in (\ref{eq:psindef}) satisfies
\begin{equation}
\begin{split}
\VV(\Psi_n^2) \leq (1 + 6u^2 + 4u^3 + u^4)^n - 1 = \widehat{\gamma}_n(\sqrt{u})^4 .
\end{split}
\label{eq:split}
\end{equation}
\end{lemma}

\begin{proof}
By definition 
$\VV(\Psi_n^2) = \EE(\Psi_n^4) - \EE(\Psi_n^2)^2,$
and from Lemma 3.1 of~\cite{doi:10.1137/22M1510819} we have $\EE(\Psi_n^2) \geq 1$. Therefore
\begin{equation}
\VV(\Psi_n^2) \leq \EE(\Psi_n^4) - 1.
\label{eq:Psivara}
\end{equation}
Let us now prove by induction that 
\begin{equation}
1 \leq \EE(\Psi_n^4) \leq (1 + 6u^2 + 4u^3 + u^4)^n.
\label{eq:inducta}
\end{equation}
First we know that
$\Psi_1^4 = (1+\delta_1)^4 = 1 + 4\delta_1 + 6\delta_1^2 + 4 \delta_1^3 + \delta_1^4,$
and then, since rounding errors obtained through stochastic rounding are of mean $0$, we have 
$\EE(\Psi_1^4) = 1 + \EE(6\delta_1^2 + 4 \delta_1^3 + \delta_1^4).$
Therefore 
$1 \leq \EE(\Psi_1^4) \leq (1 + 6u^2 + 4u^3 + u^4).$
Let us now assume that the inequality (\ref{eq:inducta}) holds for $\Psi_{n-1}$. Then
$\Psi_n^4 = (1+\delta_n)^4 \Psi_{n-1}^4,$
so, using the law of total expectation, we can write
\begin{equation}
\EE(\Psi_n^4) = \EE((1+\delta_n)^4 \Psi_{n-1}^4) = \EE(\EE((1+\delta_n)^4 \Psi_{n-1}^4 | \delta_1,\ldots,\delta_{n-1})).
\label{eq:Psifour}
\end{equation}
Since $\delta_1,\ldots,\delta_{n-1}$ are fixed, $\Psi_{n-1}^4$ is also fixed and we may write
\begin{equation}
\begin{split}
    \EE(\EE((1+\delta_n)^4 \Psi_{n-1}^4 | \delta_1,\ldots,\delta_{n-1})) &= \EE(\Psi_{n-1}^4\EE((1+\delta_n)^4 | \delta_1,\ldots,\delta_{n-1}))\\
    &= \EE(\Psi_{n-1}^4\EE(1 + 6\delta_n^2 + 4 \delta_n^3 + \delta_n^4 | \delta_1,\ldots,\delta_{n-1})),
\end{split}
\label{eq:deltafour}
\end{equation}
because rounding errors obtained through stochastic rounding are mean-independent of mean $0$.
Since for $k = 1,\ldots,n, \ \abs{\delta_k} \leq u$, we have
    $$\EE(\Psi_{n-1}^4) \leq \EE(\Psi_{n-1}^4\EE(1 + 6\delta_n^2 + 4 \delta_n^3 + \delta_n^4 | \delta_1,\ldots,\delta_{n-1})) \leq \EE(\Psi_{n-1}^4(1 + 6u^2 + 4u^3 + u^4)).$$
Using this in (\ref{eq:Psifour})
and (\ref{eq:deltafour}) gives 
    $1\leq \EE(\Psi_{n}^4) \leq (1 + 6u^2 + 4u^3 + u^4)\EE(\Psi_{n-1}^4)$
and hence
    $$1\leq \EE(\Psi_{n}^4) \leq (1 + 6u^2 + 4u^3 + u^4)^n.$$
So, using this in (\ref{eq:Psivara}) we arrive
at (\ref{eq:split}). 

\end{proof}

\subsubsection{Bound on the Standard Deviation of an Inner Product with a Random Variable}
Here, and in the rest of this document, 
for a vector-valued random variable $\bx \in \mathbbm{R}^n$ we use the standard deviation notation 
$\sigma(\bx)$ in a componentwise manner.
So 
$\sigma(\bx)_i$ is $\sigma(x_i)$.
We also let $\mu_\bx \in \mathbbm{R}^n$ denote the mean, so that 
$(\mu_\bx)_i = \EE(x_i)$.

 The following theorem bounds the standard deviation for an inner product under stochastic rounding involving a random vector.

\begin{theorem}[Standard deviation of an inner product with random variable]
\label{theorem:std-dev-inner}
 Let $\bx$ be a discrete vector-valued random variable with bounded support.
  Choose $k > 0 $ such that each coordinate of $\bx$ satisfies $x_i \in [\EE(x_i)-k\sigma(x_i), \EE(x_i)+k\sigma(x_i)]$ almost surely. Let 
   $
    \widehat{y} = \overline{\ba^T\bx},
    $
    where 
  $\ba$ is deterministic.
    Then
\begin{equation*}
\sigma(\widehat{y}) \leq \abs{\ba}^T\abs{\mu_{\bx}}\left(\widetilde{\gamma}_n(u)  + \frac{\widehat{\gamma}_n(\sqrt{u})}{\sqrt{2}}\right) + \abs{\ba}^T\sigma(\bx)\left( 1 + \widetilde{\gamma}_n(u) + \frac{k\widehat{\gamma}_n(\sqrt{u})}{\sqrt{2}}\right).
\end{equation*}
\begin{equation*}
\end{equation*}
\end{theorem}
\begin{proof}
Since 
$\sigma(f + g) \leq \sigma(f) + \sigma(g)$, 
it follows from (\ref{eq:yhat}) and (\ref{eq:psialtdef}) that 
$$
\VV(\widehat{y}) \leq \left(\sum_{i=1}^{n} \sigma (a_i x_i \psi_i)\right)^2 = \left(\sum_{i=1}^{n}\abs{a_i} \sqrt{\VV (x_i \psi_i)}\right)^2.
$$
Because we are not assuming independence between the input data and the product of rounding errors, we will use the following formula for the variance of a product of two random variables~\cite{goodman-var}:
\begin{equation*}
\begin{split}
    \VV(x_i \psi_i) &= \cov(x_i^2,\psi_i^2) + \VV(x_i)\VV(\psi_i) + \VV(x_i)\EE(\psi_i)^2 + \VV(\psi_i)\EE(x_i)^2\\
    &+ \EE(\psi_i)^2\EE(x_i)^2 - (\cov(x_i,\psi_i) +  \EE(x_i)\EE(\psi_i))^2.
\end{split}
\end{equation*}
Note that, as shown in the proof of Theorem \ref{theorem:expected-value_aX}, using the law of total expectation and $\EE\left( \psi_i| \bx \right) = 1$, we have $\EE(x_i\psi_i) = \EE(x_i)$. We can then write
\begin{equation*}
\begin{split}
   \cov(x_i,\psi_i) = \EE(x_i\psi_i) - \EE(x_i)\EE(\psi_i) = \EE(x_i) - \EE(x_i) = 0.
\end{split}
\end{equation*}
This gives 
$$
\sigma(\widehat{y}) \leq \sum_{i=1}^{n} \abs{a_i}\sqrt{\cov(x_i^2,\psi_i^2) + \VV(x_i)\VV(\psi_i) + \VV(x_i)\EE(\psi_i)^2 + \VV(\psi_i)\EE(x_i)^2}, 
$$
which, using the Cauchy-Schwarz inequality, simplifies to
$$
\sigma(\widehat{y}) \leq \sum_{i=1}^{n} \abs{a_i}\sqrt{\sqrt{\VV(x_i^2)\VV(\psi_i^2)} + \VV(x_i)\VV(\psi_i) + \VV(x_i)\EE(\psi_i)^2 + \VV(\psi_i)\EE(x_i)^2}.
$$
Using the bounds in Lemma~\ref{lem:xsqbd} 
and Lemma~\ref{lem:psinsqbd} we can write
$$
\sigma(\widehat{y}) \leq \sum_{i=1}^{n} \abs{a_i}\sqrt{\sqrt{\frac{(\abs{\EE(x_i)}+k\sigma(x_i))^4}{4}}\widehat{\gamma}_n(\sqrt{u})^2 + \VV(x_i)\gamma_{n}(u^2) + \VV(x_i) + \gamma_{n}(u^2)\mu_{x_i}^2},
$$
which then leads to
\begin{equation}
\begin{split}
    \sigma(\widehat{y})& \leq  \widehat{\gamma}_n(\sqrt{u})\sum_{i=1}^{n}\abs{a_i}\frac{\abs{\mu_{x_i}} + k\sigma(x_i)}{\sqrt{2}} + \widetilde{\gamma}_n(u)\sum_{i=1}^{n} \abs{a_i}\sigma(x_i)\\
    &+ \sum_{i=1}^{n} \abs{a_i} \sigma(x_i) + \widetilde{\gamma}_n(u) \sum_{i=1}^{n} \abs{a_i}\abs{\mu_{x_i}},
\end{split}
\end{equation}
and the result follows.
\end{proof}

Note that this result has three main components.
The term
$
 \abs{\ba}^T\widetilde{\gamma}_n(u) \abs{\mu_{\bx}}
$
matches the bound in Theorem~\ref{theorem:elarar} when $\bx$ is deterministic. 
The term
$
\abs{\ba}^T\sigma(\bx) (1 + \widetilde{\gamma}_n(u))
$
accounts for the propagation of the standard deviation of $\bx$ through the computation.
The term
$
\abs{\ba}^T \widehat{\gamma}_n(\sqrt{u})\left( \abs{\mu_{\bx}}+ k\sigma(\bx) \right) 
/\sqrt{2}
$
accounts for interaction between stochastic rounding errors and randomness coming from the input data.

Theorem~\ref{lemma:variance-inde} in the Appendix
derives a result under the additional assumption 
of independence between the random variable input and the product of rounding error terms. In this case the last contribution disappears.

\subsection{Experimental Results for Inner Products}
\label{sec:expe-inner-product}
In this subsection we provide numerical experiments that illustrate the results of subsections~\ref{sec:expectation-inner-product} and \ref{sec:variance-inner-product}.
Experiments are carried out using MATLAB R2026a. Since we typically want to compute inner products of varying sizes using stochastic rounding we chose to use the ChopBLAS~\cite{ChopBLAS} library. This MATLAB library implements BLAS (Basic Linear Algebra Subprograms) functions with every operation rounded using the chop~\cite{doi:10.1137/19M1251308, Chop} MATLAB library. 

Unless specified otherwise the default setup for computations is to use IEEE 754 half-precision.
To estimate $\EEdx(\overline{\ba^T\bx})$ and $\sigma(\overline{\ba^T\bx})$ we run the stochastic inner product $n_{\mathrm{samples}}$ times.
Note that each realisation of $\overline{\ba^T\bx}$ amounts to one sample of $\bx$ and one stochastically rounded inner product---there are two sources of randomness. In these experiments the fixed vector $\ba$ is taken as a single sample from the same distribution as $\bx$. 

\begin{figure}[htbp]
\centering
  \includegraphics[width=0.45\textwidth]{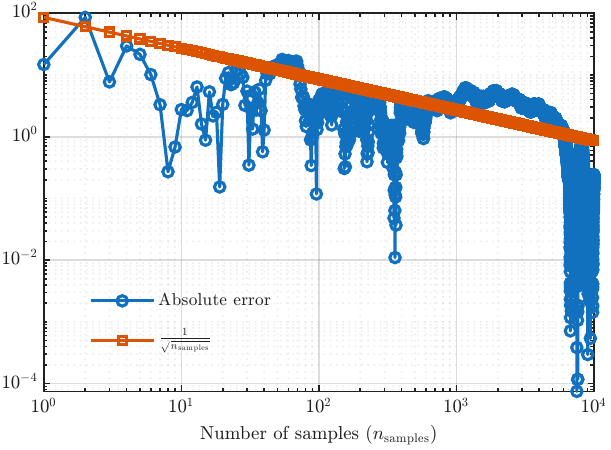}
  \includegraphics[width=0.45\textwidth]{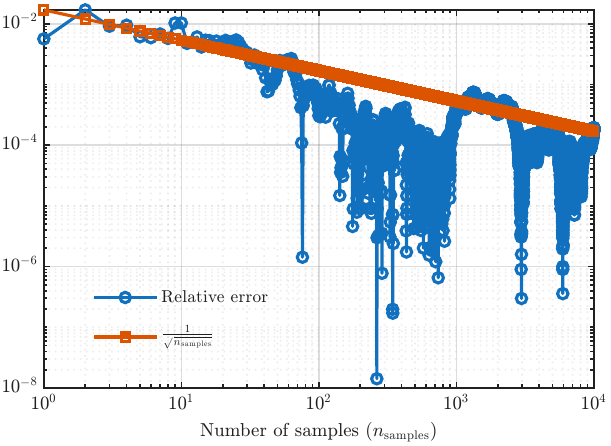}
\centering
\caption{Half precision computation. Error between the sample average approximating the expected value under stochastic rounding and $\ba^T\EEx(\bx)$ as the number of samples is varied. We used vectors of dimension $n = 10^4$. The reference slope is  $1/\sqrt{n_{\mathrm{samples}}}$. Parameters and inputs taken from a Gaussian $\mathcal{N}(0,1)$ on the left and uniform $\mathcal{U}(0,1)$ on the right.}
\label{fig:inner-product-expectation}
\end{figure}

To illustrate Theorem~\ref{theorem:expected-value_aX} we show in Figure~\ref{fig:inner-product-expectation} the evolution of the error between the sample average estimate of $\EEdx(\overline{\ba^T\bx})$ and the 
reference value $\ba^T\EEx(\bx)$, computed in double precision. In this case $\bx$ has dimension ${10}^4$ with independent $\mathcal{U}(0,1)$ or $\mathcal{N}(0,1)$ entries, and 
we vary $n_{\mathrm{samples}}$ from ${10}^{0}$ to ${10}^{4}$. We see in Figure~\ref{fig:inner-product-expectation} that the error generally decreases as $1/\sqrt{n_{\mathrm{samples}}}$, agreeing with the classical sampling error. 
Note that for the $\mathcal{N}(0,1)$ distribution the expected value of $\bx$ is zero, we therefore show the absolute error, while for the $\mathcal{U}(0,1)$ we use the relative error. 

\begin{figure}[htbp]
\centering
    \includegraphics[width=0.45\textwidth]{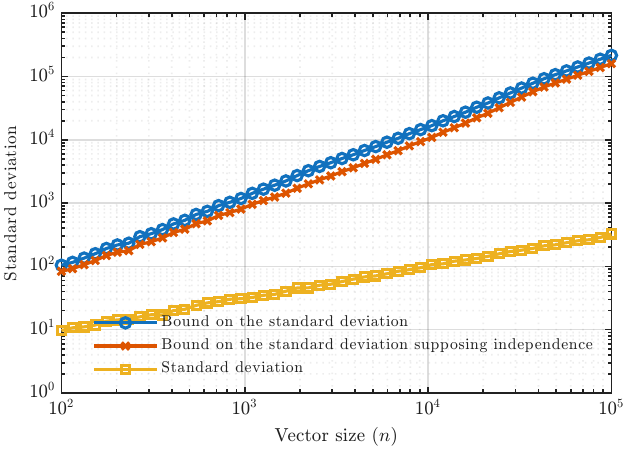}
    \includegraphics[width=0.45\textwidth]{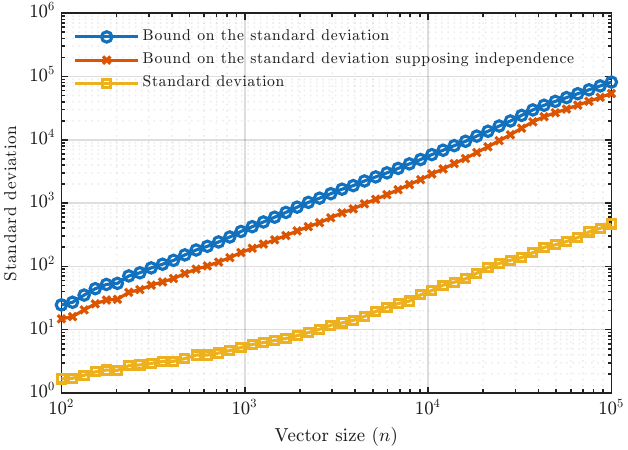}
\centering
\caption{Half precision computation. Standard deviation and its bounds, for an inner product between vectors of size $n$ evaluated under stochastic rounding. Parameters and inputs taken from a Gaussian $\mathcal{N}(0,1)$ on the left and uniform $\mathcal{U}(0,1)$ on the right.}
\label{fig:inner-product-variance}
\end{figure}

Figure~\ref{fig:inner-product-variance} shows the behaviour of the standard deviation of $\overline{\ba^T\bx}$ and its corresponding theoretical bounds as a function of the size of the vector $n$. Here we have fixed $n_{\mathrm{samples}} = {10}^{3}$ in order to estimate the standard deviation in the computed results.

In Figure~\ref{fig:inner-product-variance} we observe that the bound captures the behaviour of the observed standard deviation, it is however more pessimistic for the Gaussian distribution. This result is in line with previous work showing that standard computations in linear algebra and artificial neural networks which involve mean-zero random variable inputs typically result in smaller rounding errors~\cite{higham_sharper_2020, Beuzeville2026}.

\section{Expected Value of a Neural Network Output Under Stochastic Rounding}
\label{sec:true-expected-value}
Artificial neural networks use a concatenation 
of linear and nonlinear operations \cite{Beuzeville2026,HHdl2019}.
Our aim here is to extend the analysis of inner products in the previous sections to this more general case. We will focus on activations that use the ReLU function $\relu(x) = \max(x,0)$.
We note that given a floating point argument the 
$\relu$ function is evaluated exactly under stochastic rounding. This motivates the analysis in this section, which shows that, under appropriate circumstances, the exactness 
in expectation described in Theorem~\ref{theorem:expected-value_aX} carries through.

We consider basic feedforward ReLU networks.
We will use the notation from \cite{HHdl2019} except that, for simplicity, the bias vectors will be incorporated into the weight matrices. So at level $\ell$ with $n_\ell-1$ neurons, the weight matrix 
$W^{[\ell]} \in \RR^{(n_\ell  -1) \times n_{\ell-1}}$
has a final column that records the bias.
Given a deterministic input $\bx \in \RR^{n_0-1}$ we have
\begin{eqnarray}
 \ba^{[0]}(\bx) &=& 
  \left[
\begin{array}{c}
 \bx\\
 1
  \end{array}
  \right]
  \in \RR^{n_0}
 \label{eq:nnb1}
\\
 \ba^{[\ell]}(\bx) &=& 
 \left[
\begin{array}{c}
 \relu \left( W^{[\ell]} \ba^{[\ell-1]}(\bx) \right)
 \\
  1
  \end{array}
  \right]
 \in \RR^{n_\ell}, \quad \mathrm{for~} \ell = 1, 2, \ldots, L. 
 \label{eq:nnbell}
\end{eqnarray}
Here, $F(\bx) = \ba^{[L]}(\bx)$ is the final output, and we ignore the last component (equal to one) for classification purposes.

Similarly, the stochastically rounded computation may be written
\begin{eqnarray}
\label{eq:neural-network}
 \ba^{[0]}(\bx) &=& 
 \left[
\begin{array}{c}
 \bx\\
   1
    \end{array}
  \right]
  \in \RR^{n_0}
 \label{eq:nnb1b}
\\
 \widehat{\ba}^{[\ell]}(\bx) &=& 
 \left[
\begin{array}{c}
 \overline{\relu \left( W^{[\ell]} 
 \widehat{\ba}^{[\ell-1]}(\bx) \right)}
 \\
  1
  \end{array}
  \right]
 \in \RR^{n_\ell}, \quad \mathrm{for~} \ell = 1, 2, \ldots, L. 
 \label{eq:nnb2b}
\end{eqnarray}
 
Let us denote the error between the exact result and the expectation of the computed result for each layer by 
\begin{equation}
  \err^{[\ell]} = \abs{\EE[\widehat{\ba}^{[\ell]}(\bx)] - \ba^{[\ell]}(\bx)}\quad \mathrm{for~} \ell = 1, 2, \ldots, L,
  \label{eq:errl}
\end{equation}
where the absolute value is to be taken componentwise.

In the next subsection we give 
conditions under which 
we have a true result in expectation for a single-layer neural network. This acts as the base case for an induction proof, for which the induction step is given in 
subsection~\ref{sec:heredite-case-expectation}.
In subsection~\ref{sec:final-case-expectation}, we then give a general condition which ensures that a neural network gives a true result in expectation under stochastic rounding.

We emphasize that the input $\bx$ is assumed to be deterministic. Hence, we use $\EE$ without subscripts
to denote expectation over the stochastic rounding.
Also, to avoid repetition, in the proofs below all equalities between random variables are to be interpreted as holding with probability one.

\subsection{Error for the First Layer}
\label{sec:base-case-expectation}

As mentioned in subsection~\ref{subsec:flops},
a floating point operation 
under stochastic rounding is consistent with 
Model~\ref{model:model-aritm} if $u$ is replaced by $2u$.
It follows~\cite{high:ASNA2,doi:10.1137/20M1334796} that 
the computed matrix-vector product $\overline{W^{[1]} \ba^{[0]}(\bx)}$ satisfies
\begin{equation}
    \abs{W^{[1]} \ba^{[0]}(\bx) - \overline{W^{[1]} \ba^{[0]}(\bx)}} \leq \rho_{n_{0}} \abs{W^{[1]}}\abs{\ba^{[0]}(\bx)},
    \label{eq:mvprod}
\end{equation}
where 
$$
\rho_{n_{0}} = \frac{2n_{0}u}{1-2n_{0}u},
$$
and all inequalities and absolute values are to be taken componentwise. (Note that~\cite{doi:10.1137/20M1334796} shows this deterministic bound can be replaced by a bound $\widetilde{\rho}_{n_{0}}$, equivalent to $\lambda \sqrt{n_{0}}u$, at the cost of it being true with probability $1-2\text{exp}({-\lambda^2}/{2})$ for every component.)

This computed matrix-vector product is then guaranteed to have the same sign as the true matrix-vector product if
\begin{equation}
\frac{1}{\kappa_1} >\rho_{n_{0}},
\label{eq:onesign}
\end{equation}
where 
\begin{equation}
\kappa_1 := \max_i \frac{(\abs{W^{[1]}}\abs{\ba^{[0]}(\bx)})_i}{\abs{W^{[1]} \ba^{[0]}(\bx)}_i},
\end{equation}
is the componentwise relative condition number of the matrix vector product.
Intuitively, if the rounding does not change 
the sign of the argument being fed into ReLU, then 
the linearity of the 
inner product,
the exactness of the ReLU, and the piecewise linearity of the ReLU combine to give exactness in expectation.
The next lemma formalizes this idea.

\begin{lemma}[Condition for an exact result in expectation of a one-layer neural network]
\label{lemma:init}
Recall that $\ba^{[1]}(\bx) = \relu \left( W^{[1]} \ba^{[0]}(\bx) \right)$ denotes the output of a one-layer neural network and $\widehat{\ba}^{[1]}(\bx) = \overline{\relu \left( W^{[1]} \ba^{[0]}(\bx) \right)}$ its associated stochastic rounding evaluation. 
If 
(\ref{eq:onesign}) holds, then 
\begin{equation}
\err^{[1]} = \abs{\EE[\overline{\relu \left( W^{[1]} \ba^{[0]}(\bx) \right)}] - \relu \left( W^{[1]} \ba^{[0]}(\bx) \right)} = 0
\label{eq:errz}
\end{equation}
and, with probability one,
\begin{equation}
\sign(\EE(\relu(\overline{W^{[1]} \ba^{[0]}(\bx)}))) = \sign(\relu(\overline{W^{[1]} \ba^{[0]}(\bx)})).
\label{eq:errzb}
\end{equation} 
\end{lemma}
\begin{proof}
If 
(\ref{eq:onesign}) holds, then 
 $\sign(\overline{W^{[1]} \ba^{[0]}(\bx)}) = \sign(W^{[1]} \ba^{[0]}(\bx))$ is guaranteed.
 Because $W^{[1]} \ba^{[0]}(\bx)$ is one-signed, ReLU acts always as the identity function (in the positive case) or always as the zero function (in the negative case), so 
$$
\EE(\overline{\relu \left( W^{[1]} \ba^{[0]}(\bx) \right)}) = \relu \left( \EE(\overline{W^{[1]} \ba^{[0]}(\bx)}) \right).
$$
We know from Theorem~\ref{theorem:expectation-ps} that deterministic inner products are exact in expectation, so 
$  \EE(\overline{W^{[1]} \ba^{[0]}(\bx)})  = W^{[1]} \ba^{[0]}(\bx)$,
and 
(\ref{eq:errz}) follows.
Moreover, since $\sign(\overline{W^{[1]} \ba^{[0]}(\bx)}) = \sign(W^{[1]} \ba^{[0]}(\bx))$ is guaranteed, we have~(\ref{eq:errzb}).
\end{proof}
\subsection{Error for a General Layer}
\label{sec:heredite-case-expectation}

We now extend Lemma~\ref{lemma:init} to the case of a general layer of a neural network.

\begin{lemma}[Condition for an exact result in expectation at a general layer]
\label{lemma:heredite}
Suppose that $\err^{[\ell-1]} = 0$ in (\ref{eq:errl}) and, with probability one, 
$
\sign(\EE(\widehat{\ba}^{[\ell-1]}(\bx))) = \sign(\widehat{\ba}^{[\ell-1]}(\bx))
$.
If 
\begin{equation}
\frac{1}{\kappa_\ell} > \rho_{n_{\ell-1}},
\label{eq:Wineq}
\end{equation}
where
\begin{equation}
\kappa_\ell := \max_i \frac{(\abs{W^{[\ell]}}\abs{\widehat{\ba}^{[\ell-1]}(\bx)})_i}{\abs{W^{[\ell]} \widehat{\ba}^{[\ell-1]}(\bx)}_i},
\end{equation}
and $W^{[\ell]} \widehat{\ba}^{[\ell-1]}(\bx)$ is one-signed, both with probability one, then 
\begin{equation}
\sign(\EE(\widehat{\ba}^{[\ell]}(\bx))) = \sign(\widehat{\ba}^{[\ell]}(\bx))
\label{eq:l6a}
\end{equation}
with probability one, and
$\err^{[\ell]} = 0$.
\end{lemma}
\begin{proof}
From (\ref{eq:Wineq}) and (\ref{eq:mvprod}) we have 
$$
\sign(\overline{W^{[\ell]} \widehat{\ba}^{[\ell-1]}(\bx)}) = \sign(W^{[\ell]} \widehat{\ba}^{[\ell-1]}(\bx)).
$$
Now since $W^{[\ell]} \widehat{\ba}^{[\ell-1]}(\bx)$ is one-signed, using Theorem~\ref{theorem:expected-value_aX} we have 
$$
\sign(W^{[\ell]} \widehat{\ba}^{[\ell-1]}(\bx)) = 
\sign(\EE( W^{[\ell]} \widehat{\ba}^{[\ell-1]}(\bx)))
=
\sign(W^{[\ell]} \EE(\widehat{\ba}^{[\ell-1]}(\bx))).
$$
Hence, 
\[
\sign(\overline{W^{[\ell]} \widehat{\ba}^{[\ell-1]}(\bx)}) = \sign(W^{[\ell]} \EE(\widehat{\ba}^{[\ell-1]}(\bx))).
\]
Therefore 
$\EE[\overline{\relu \left( W^{[\ell]} \widehat{\ba}^{[\ell-1]}(\bx) \right)}] = \relu \left( W^{[\ell]} \EE(\widehat{\ba}^{[\ell-1]}(\bx)) \right)$.
We then obtain
(\ref{eq:l6a}) and, since 
$\err^{[\ell-1]} = 0$, we have 
$
\err^{[\ell]} = 0
$. 
\end{proof}

\subsubsection{Remark on the Assumption that $W^{[\ell]} \widehat{\ba}^{[\ell-1]}(\bx)$ is One-signed}
In our experiments, the condition (\ref{eq:Wineq}) was usually sufficient to ensure that 
$$
\sign(\overline{W^{[\ell]} \widehat{\ba}^{[\ell-1]}(\bx)}) = \sign(W^{[\ell]}\ba^{[\ell-1]}(\bx)).
$$
In the proof of Lemma~\ref{lemma:heredite} we, however, needed $W^{[\ell]} \widehat{\ba}^{[\ell-1]}(\bx)$ to be one-signed to obtain this result. But since $\widehat{\ba}^{[\ell-1]}(\bx)$ is a vector of random variables, even if it is one-signed and of expected value $\ba^{[\ell-1]}(\bx)$, there is no reason for $W^{[\ell]} \widehat{\ba}^{[\ell-1]}(\bx)$ to also be one-signed.
There are however some practical ways of evaluating this assumption.
We can say that $W^{[\ell]}\widehat{\ba}^{[\ell-1]}(\bx)$ is one-signed of the same sign as  $W^{[\ell]}\ba^{[\ell-1]}(\bx)$ if 
$$\abs{W^{[\ell]}(\widehat{\ba}^{[\ell-1]}(\bx) - \ba^{[\ell-1](\bx)})} < \abs{W^{[\ell]}\ba^{[\ell-1](\bx)}}.$$
Since
$$\abs{W^{[\ell]}(\widehat{\ba}^{[\ell-1]}(\bx) - \ba^{[\ell-1](\bx)})} \leq  \abs{W^{[\ell]}} \abs{\widehat{\ba}^{[\ell-1]}(\bx) - \ba^{[\ell-1](\bx)}},$$
 if there exists $\alpha > 0$ such that $\abs{\widehat{\ba}^{[\ell-1]}(\bx) - \ba^{[\ell-1](\bx)}} \leq \alpha \abs{\ba^{[\ell-1]}(\bx)}$, then
$$\abs{W^{[\ell]}(\widehat{\ba}^{[\ell-1]}(\bx) - \ba^{[\ell-1](\bx)})} \leq \alpha \abs{W^{[\ell]}} \abs{\ba^{[\ell-1]}(\bx)},$$
which can be rewritten as
$$
\abs{W^{[\ell]}(\widehat{\ba}^{[\ell-1]}(\bx) - \ba^{[\ell-1](\bx)})} \leq \abs{W^{[\ell]}\ba^{[\ell-1](\bx)}} \alpha \frac{\abs{W^{[\ell]}} \abs{\ba^{[\ell-1]}(\bx)}}{\abs{W^{[\ell]}\ba^{[\ell-1](\bx)}}}.
$$
So if 
$$
\alpha \max_i \frac{(\abs{W^{[\ell]}} \abs{\ba^{[\ell-1]}(\bx)})_i}{\abs{W^{[\ell]}\ba^{[\ell-1](\bx)}}_i} := \alpha \kappa_\ell(\ba) < 1,
$$
which means
$
\kappa_\ell(\ba) < 1/\alpha
$, 
then $W^{[\ell]} \widehat{\ba}^{[\ell-1]}(\bx)$ is one-signed of the same sign as $W^{[\ell]}\ba^{[\ell-1]}(\bx)$.


Note that to obtain this $\alpha > 0$ one can use the forward error bound of a neural network as established in~\cite{Beuzeville2026}.

Then, once $\alpha$ is established, it is enough to ensure that 
$
\kappa_\ell(\ba) < 1/\alpha,
$
to know that $W^{[\ell]} \widehat{\ba}^{[\ell-1]}(\bx)$ is one-signed of the same sign as $W^{[\ell]}\ba^{[\ell-1]}(\bx)$.

\subsection{Condition for an Exact Result for a Neural Network in Expectation}
\label{sec:final-case-expectation}
We now combine Lemma~\ref{lemma:init} and Lemma~\ref{lemma:heredite} to give sufficient conditions on the neural network parameters and input for an exact result in expectation under stochastic rounding.
\begin{theorem}[Condition for an exact result in expectation]
\label{theorem:true-result}
Consider a neural network of the form~(\ref{eq:nnb1})--(\ref{eq:nnbell}).
Let $\widehat{\by}$ denote the computed result with stochastic rounding. Under the assumption that for $\ell \in [1,L]$ 
\begin{equation}
\frac{1}{\kappa_\ell} > \rho_{n_{\ell-1}},
\label{eq:maincond}
\end{equation}
and $W^{[\ell]} \widehat{\ba}^{[\ell-1]}(\bx)$ is one-signed, both with probability one, for each $\ell \in [1,L]$ we have 
$$
\sign(\EE(\widehat{\ba}^{[\ell]}(\bx))) = \sign(\widehat{\ba}^{[\ell]}(\bx)),
$$
and
$$
\err^{[\ell]} = 0.
$$
In particular,
$
\err^{[L]} = \abs{\EE[\widehat{\by}] - F(\bx)} = 0$, so the computation is exact in expectation.
\end{theorem}

\begin{proof}
For $\ell = 1$ in (\ref{eq:maincond}), using Lemma~\ref{lemma:init} we have 
$$
\sign(\EE(\relu(\overline{W^{[1]} \ba^{[0]}(\bx)}))) = \sign(\relu(\overline{W^{[1]} \ba^{[0]}(\bx)}))
$$ 
and 
$$
\err^{[1]} = \abs{\EE[\overline{\relu \left( W^{[1]} \ba^{[0]}(\bx) \right)}] - \relu \left( W^{[1]} \ba^{[0]}(\bx) \right)} = 0,
$$
which gives the base case of our induction proof.
Then for any given $\ell \in [2,L]$, let us suppose that $\err^{[\ell-1]} = 0$ and 
$
\sign(\EE(\widehat{\ba}^{[\ell-1]}(\bx))) = \sign(\widehat{\ba}^{[\ell-1]}(\bx))
$.
Then, using (\ref{eq:maincond}) we may apply 
 Lemma~\ref{lemma:heredite} to deduce $\err^{[\ell]}  = 0$ and
$
\sign(\EE(\widehat{\ba}^{[\ell]}(\bx))) = \sign(\widehat{\ba}^{[\ell]}(\bx))
$,
 concluding the proof by induction.
\end{proof}

Note that Theorem~\ref{theorem:true-result} gives conditions under which, at every layer, the computed preactivation output $\overline{W^{[\ell]}\widehat{\ba}^{[\ell-1]}(\bx)}$
is almost surely one-signed with the same sign as the true preactivation output $W^{[\ell]}\ba^{[\ell-1]}(\bx)$. These are sufficient conditions, but, as the proof of Theorem~\ref{theorem:true-result} shows, it is the one-signed property that we use to give exactness in expectation.

Condition (\ref{eq:maincond})
in Theorem~\ref{theorem:true-result} depends on the computed output from each layer. However we know from standard error analysis that for $\ell \in [1,L]$
\begin{equation*}
    \abs{W^{[\ell]} \widehat{\ba}^{[\ell-1]}(\bx) - \overline{W^{[\ell]} \widehat{\ba}^{[\ell-1]}(\bx)}} \leq \rho_{n_{\ell-1}} \abs{W^{[\ell]}}\abs{\widehat{\ba}^{[\ell-1]}(\bx)}
\end{equation*}
with probability one. We could therefore 
derive an alternative, more complicated, condition in terms of the neural network parameters and input data. 

It is also important to underline that since this inequality originates from backward error analysis, the term $\rho_{n_{\ell-1}}$ could, with further assumptions, either on the behaviour of rounding errors or on the distribution of input data and weights, be replaced by a less restrictive term. 

\section{Standard Deviation of the Output of a Neural Network Under Stochastic Rounding}
\label{sec:variance}

In section~\ref{sec:true-expected-value}, we showed how one can ensure that a neural network gives a true result in expectation under stochastic rounding; the goal of this section is to evaluate how outputs spread around this expectation. 
As in section~\ref{sec:true-expected-value}, we will use induction.
This section is therefore organised as follows: in subsection~\ref{sec:variance-relu} we 
focus on the ReLU function.
 In subsection~\ref{sec:variance-first-layer} we show how the standard deviation of a single-layer neural network can be bounded. This subsection acts as the base case for the induction proof. The induction step is then given in subsection~\ref{sec:variance-l-layer}, and the general bound is obtained in subsection~\ref{sec:variance-nn}.

\subsection{Standard Deviation of a Random Variable Passed through the ReLU Function} 
\label{sec:variance-relu}
Consider a vector-valued discrete random vector,
$\bx$, whose components are one-signed   and define $\by$ by  
$$
\by = \relu(\bx) = \max(0,\bx).
$$
Then for all $i$, the corresponding 
components of the variance satisfy 
\begin{equation}
\label{eq:variance-relu}
     \VV(\by)_i = \begin{cases}
    \VV(x_i),  &\text{if $x_i$ is almost surely nonnegative}, \\
    0, &\text{if $x_i$ is almost surely nonpositive.}
\end{cases}
\end{equation}
For convenience, we will 
 rewrite (\ref{eq:variance-relu}) as
\begin{equation}
\label{eq:variance-relu-final}
     \VV(\by) = \mathbbm{1}_{\{\bx \succ 0\}}\VV(\bx),
\end{equation}
where $\mathbbm{1}_{\{\bx \succ 0\}}$ is a vector, only defined for one-signed random variable vectors, of the form 
\begin{equation*}
     (\mathbbm{1}_{\{\bx \succ 0\}})_i = \begin{cases}
    1,  &\text{if $x_i$ is almost surely nonnegative}, \\
    0, &\text{if $x_i$ is almost surely nonpositive,}
\end{cases}
\end{equation*}
so the product between $\mathbbm{1}_{\{\bx \succ 0\}}$ and $\VV(\bx)$ is interpreted  componentwise.

\subsection{Standard Deviation for a Single-Layer Neural Network}
\label{sec:variance-first-layer}
A single-layer neural network evaluated under stochastic rounding takes as an input a deterministic vector, so in this subsection, the goal will be to combine the results from subsection~\ref{sec:variance-relu} and Theorem~\ref{theorem:elarar} to obtain a bound on the standard deviation of the output of a single-layer ReLU neural network.

\begin{lemma}[Standard deviation for a single-layer neural network]
\label{lemma:init-variance}
Recall that $\ba^{[1]}(\bx) = \relu \left( W^{[1]} \ba^{[0]}(\bx) \right)$ denotes the output of a single layer neural network, and $\widehat{\ba}^{[1]}(\bx) = \overline{\relu \left( W^{[1]} \ba^{[0]}(\bx) \right)}$ its associated stochastic rounding evaluation. If every component of $\overline{ W^{[1]} \ba^{[0]}(\bx)}$ is a one-signed random variable almost surely, and of the same sign as $W^{[1]} \ba^{[0]}(\bx)$, then 
\begin{equation}
    \sigma(\widehat{\ba}^{[1]}(\bx)) \leq
    \widetilde{\gamma}_{n_0}(u)\mathbbm{1}_{\{W^{[1]} \ba^{[0]}(\bx) \succ 0\}} \abs{W^{[1]}} \abs{\ba^{[0]}(\bx)}.
    \label{eq:sigmaa}
\end{equation}
\end{lemma}
\begin{proof}
Theorem~\ref{theorem:elarar} can be generalised component by component to establish that
$$
\VV(\overline{ W^{[1]} \ba^{[0]}(\bx)}) \leq 
( |W^{[1]} | \, |\ba^{[0]}(\bx)| )^2 \gamma_{n_0}(u^2).
$$
Since $\overline{ W^{[1]} \ba^{[0]}(\bx)}$ is one-signed almost surely, and of the same sign as $W^{[1]} \ba^{[0]}(\bx)$, we can use (\ref{eq:variance-relu-final}) to obtain
\begin{equation*}
     \VV(\relu (\overline{ W^{[1]} \ba^{[0]}(\bx)})) = \mathbbm{1}_{\{W^{[1]} \ba^{[0]}(\bx) \succ 0\}} \VV(\overline{ W^{[1]} \ba^{[0]}(\bx)}).
\end{equation*}
The inequality (\ref{eq:sigmaa}) then follows.
\end{proof}
This result captures the fact that for a negative output the ReLU function 
collapses the variance to zero and for a 
positive output we revert to the variance for a matrix-vector product.

\subsection{Standard Deviation through Layers}
\label{sec:variance-l-layer}
In this subsection, we follow the evolution 
of 
the standard deviation through the 
layers of a 
 neural network.

\begin{lemma}[Standard deviation evolution through layers]
\label{lemma:heredite-variance}
Recall that $\ba^{[\ell]}(\bx) = \relu \left( W^{[\ell]} \ba^{[\ell-1]}(\bx) \right)$ denotes the output of the $\ell$-th layer of a neural network, and $\widehat{\ba}^{[\ell]}(\bx) = \overline{\relu \left( W^{[\ell]} \widehat{\ba}^{[\ell-1]}(\bx) \right)}$ its associated stochastic rounding evaluation. Under the assumption that the preactivation output of layers $1,\ldots,\ell$ is a one-signed random vector of the same sign as the true preactivation output, then
\begin{equation}
\begin{split}
    \sigma(\widehat{\ba}^{[\ell]}(\bx)) &\leq \mathbbm{1}_{\{W^{[\ell]}\ba^{[\ell-1]} \succ 0\}}\abs{W^{[\ell]}}\abs{\ba^{[\ell-1]}(\bx)} \left( \widetilde{\gamma}_{n_{\ell-1}}(u) + \frac{1}{\sqrt{2}}\widehat{\gamma}_{n_{\ell-1}}(\sqrt{u}) \right)\\
    &+ \mathbbm{1}_{\{W^{[\ell]}\ba^{[\ell-1]} \succ 0\}}\abs{W^{[\ell]}}\sigma(\widehat{\ba}^{[\ell-1]}(\bx)) \left( 1 + \widetilde{\gamma}_{n_{\ell-1}}(u) + \frac{k}{\sqrt{2}} \widehat{\gamma}_{n_{\ell-1}}(\sqrt{u}) \right).
\end{split}
\label{eq:sdlayer}
\end{equation}
\end{lemma}
\begin{proof}
Since each component of $\overline{W^{[\ell]} \widehat{\ba}^{[\ell-1]}(\bx)}$ is a one-signed random variable almost surely we can use (\ref{eq:variance-relu-final}) to get
\begin{equation*}
     \VV(\widehat{\ba}^{[\ell]}(\bx)) = \mathbbm{1}_{\{W^{[\ell]}\ba^{[\ell-1]} \succ 0\}} \VV(\overline{W^{[\ell]} \widehat{\ba}^{[\ell-1]}(\bx)}).
\end{equation*}
Using Theorem~\ref{theorem:std-dev-inner}, and by the remark following Theorem~\ref{theorem:true-result}, we know that
\begin{equation*}
\begin{split}
\sigma(\overline{  W^{[\ell]} \widehat{\ba}^{[\ell-1]}(\bx)}) &\leq \abs{W^{[\ell]}} \abs{\ba^{[\ell-1]}(\bx)} \left(\widetilde{\gamma}_{n_{\ell-1}}(u) + \frac{1}{\sqrt{2}}\widehat{\gamma}_{n_{\ell-1}}(\sqrt{u})\right)\\
 &+  \abs{W^{[\ell]}}\sigma(\widehat{\ba}^{[\ell-1]}(\bx)) \left( 1 + \widetilde{\gamma}_{n_{\ell-1}}(u) + \frac{k}{\sqrt{2}} \widehat{\gamma}_{n_{\ell-1}}(\sqrt{u})\right),
\end{split}
\end{equation*}
which leads to (\ref{eq:sdlayer}).
\end{proof}
This result reflects the combination of Theorem~\ref{theorem:std-dev-inner}, which explains how the standard deviation is impacted when a random variable vector gets multiplied by a deterministic matrix under stochastic rounding, and subsection~\ref{sec:variance-relu}, which explains how ReLU then affects the resulting standard deviation.

\subsection{Standard Deviation of an Artificial Neural Network Evaluated under Stochastic Arithmetic}
\label{sec:variance-nn}
In this subsection, we combine Lemmas~\ref{lemma:init-variance} and \ref{lemma:heredite-variance} to provide a bound on the standard deviation of the output of an artificial neural network evaluated under stochastic arithmetic.

\begin{theorem}[Standard deviation of the output of an artificial neural network]
\label{theorem:std-full-nn}
Consider a neural network of the 
form~(\ref{eq:nnb1})--(\ref{eq:nnbell}).
Let $\widehat{\by}$ denote the computed result with stochastic rounding. Under the assumption that the preactivation output of each layer is a one-signed random vector of the same sign as the true preactivation output, we have the following bound for the standard deviation of the final output of the neural network
\begin{equation}
\label{eq:final-inequality-mod}
\begin{split}
\sigma(\widehat{\by}) \leq \sum_{\ell = 1}^L \left( \prod_{i=\ell}^L  \mathbbm{1}_{\{W^{[i]}\ba^{[i-1]} \succ 0\}} \abs{W^{[i]}} \right) \frac{1}{\sqrt{2}}\widehat{\gamma}_{n_{\ell-1}}(\sqrt{u}) \abs{\ba^{[\ell-1]}(\bx)} + \bigO(u).
\end{split}
\end{equation}
\end{theorem}

\begin{proof}
We will use induction over the total number of layers, $L$.
The inequality 
(\ref{eq:final-inequality-mod})
is true for $L = 1$, as seen in Lemma~\ref{lemma:init-variance}.
Suppose that (\ref{eq:final-inequality-mod}) is true when the number of layers is $L$.
We know from 
Lemma~\ref{lemma:heredite-variance} that 
\begin{equation*}
\begin{split}
    \sigma(\widehat{\ba}^{[L+1]}(\bx)) &\leq \mathbbm{1}_{\{W^{[L+1]}\ba^{[L]} \succ 0\}}\abs{W^{[L+1]}}\abs{\ba^{[L]}(\bx)} \left( \widetilde{\gamma}_{n_{L}}(u) + \frac{1}{\sqrt{2}}\widehat{\gamma}_{n_{L}}(\sqrt{u}) \right)\\
    &+ \mathbbm{1}_{\{W^{[L+1]}\ba^{[L]} \succ 0\}}\abs{W^{[L+1]}}\sigma(\widehat{\ba}^{[L]}(\bx)) \left( 1 + \widetilde{\gamma}_{n_{L}}(u) + \frac{k}{\sqrt{2}} \widehat{\gamma}_{n_{L}}(\sqrt{u}) \right).
\end{split}
\end{equation*}
Since (\ref{eq:final-inequality-mod}) is true for $L$ then 
\begin{equation*}
\begin{split}
 \widetilde{\gamma}_{n_{L}}(u)\sigma(\widehat{\ba}^{[L]}(\bx)) &\leq \sum_{\ell = 1}^L \left( \prod_{i=\ell}^L  \mathbbm{1}_{\{W^{[i]}\ba^{[i-1]} \succ 0\}} \abs{W^{[i]}} \right) \widetilde{\gamma}_{n_{L}}(u)\frac{1}{\sqrt{2}}\widehat{\gamma}_{n_{\ell-1}}(\sqrt{u}) \abs{\ba^{[\ell-1]}(\bx)}\\ 
 & +\widetilde{\gamma}_{n_{L}}(u) \bigO(u)
\end{split}
\end{equation*}
and
\begin{equation*}
\begin{split}
\frac{k}{\sqrt{2}}\widehat{\gamma}_{n_L}(\sqrt{u})\sigma(\widehat{\ba}^{[L]}(\bx)) &\leq   \sum_{\ell = 1}^L \left( \prod_{i=\ell}^L  \mathbbm{1}_{\{W^{[i]}\ba^{[i-1]} \succ 0\}} \abs{W^{[i]}} \right) \widehat{\gamma}_{n_L}(\sqrt{u})\frac{k}{2}\widehat{\gamma}_{n_{\ell-1}}(\sqrt{u}) \abs{\ba^{[\ell-1]}(\bx)}\\ 
 & +\widehat{\gamma}_{n_{L}}(\sqrt{u}) \bigO(u).
\end{split}
\end{equation*}
Since $L$ and each $n_i$ for $i \in [1,L]$ are fixed, and since $\widetilde{\gamma}_{n_{i}} = \sqrt{n_i}u + \bigO(u^2)$, we have 
$\widetilde{\gamma}_{n_{L}}(u)\sigma(\widehat{\ba}^{[L]}(\bx)) = \bigO(u^{3/2})$
and
$\frac{k}{\sqrt{2}}\widehat{\gamma}_{n_{L}}(\sqrt{u})\sigma(\widehat{\ba}^{[L]}(\bx)) = \bigO(u).$
Therefore we can write
\begin{equation*}
\sigma(\widehat{\ba}^{[L+1]}(\bx)) \leq \mathbbm{1}_{\{W^{[L+1]}\ba^{[L]} \succ 0\}}\abs{W^{[L+1]}} \left( \frac{1}{\sqrt{2}}\widehat{\gamma}_{n_{L}}(\sqrt{u}) \abs{\ba^{[L]}(\bx)}
    + \sigma(\widehat{\ba}^{[L]}(\bx))\right) + \bigO(u).
\end{equation*}
We then use (\ref{eq:final-inequality-mod}) to get a bound on $\sigma(\widehat{\ba}^{[L]}(\bx))$, which leads to
\begin{equation*}
\begin{split}
    \sigma(\widehat{\ba}^{[L+1]}(\bx)) &\leq \mathbbm{1}_{\{W^{[L+1]}\ba^{[L]} \succ 0\}}\abs{W^{[L+1]}} \frac{1}{\sqrt{2}}\widehat{\gamma}_{n_{L}}(\sqrt{u}) \abs{\ba^{[L]}(\bx)}
    + \\
    &\mathbbm{1}_{\{W^{[L+1]}\ba^{[L]} \succ 0\}}\abs{W^{[L+1]}} \sum_{\ell = 1}^L \left( \prod_{i=\ell}^L  \mathbbm{1}_{\{W^{[i]}\ba^{[i-1]}\succ 0\}} \abs{W^{[i]}} \right) \frac{1}{\sqrt{2}}\widehat{\gamma}_{n_{\ell-1}}(\sqrt{u}) \abs{\ba^{[\ell-1]}(\bx)} + \bigO(u).
\end{split}
\end{equation*}
Now 
$\mathbbm{1}_{\{W^{[L+1]}\ba^{[L]} \succ 0\}}\abs{W^{[L+1]}}$ can be incorporated into the product term, which means
\begin{equation*}
\begin{split}
    \sigma(\widehat{\ba}^{[L+1]}(\bx)) &\leq \mathbbm{1}_{\{W^{[L+1]}\ba^{[L]} \succ 0\}}\abs{W^{[L+1]}}\frac{1}{\sqrt{2}}\widehat{\gamma}_{n_{L}}(\sqrt{u}) \abs{\ba^{[L]}(\bx)}
    + \\
    &\sum_{\ell = 1}^L \left( \prod_{i=\ell}^{L+1}  \mathbbm{1}_{\{W^{[i]}\ba^{[i-1]}\succ 0\}} \abs{W^{[i]}} \right) \frac{1}{\sqrt{2}}\widehat{\gamma}_{n_{\ell-1}}(\sqrt{u})  \abs{\ba^{[\ell-1]}(\bx)} + \bigO(u).
\end{split}
\end{equation*}
Since $\mathbbm{1}_{\{W^{[L+1]}\ba^{[L]} \succ 0\}}\abs{W^{[L+1]}}\frac{1}{\sqrt{2}}\widehat{\gamma}_{n_{L}}(\sqrt{u}) \abs{\ba^{[L]}(\bx)}$ is the $L+1$-th term of the remaining sum, we then have
\begin{equation*}
\begin{split}
    \sigma(\widehat{\ba}^{[L+1]}(\bx)) &\leq \sum_{\ell = 1}^{L+1} \left( \prod_{i=\ell}^{L+1}  \mathbbm{1}_{\{W^{[i]}\ba^{[i-1]}\succ 0\}} \abs{W^{[i]}} \right) \frac{1}{\sqrt{2}}\widehat{\gamma}_{n_{\ell-1}}(\sqrt{u}) \abs{\ba^{[\ell-1]}(\bx)} + \bigO(u).
\end{split}
\end{equation*}
\end{proof}

A key observation is that 
the bound on the standard deviation typically scales with the total number of layers $L$ and with the fourth root of the number of neurons of every layer multiplied by the square root of the unit roundoff $u$.
Hence the bound allows a positive conclusion to be drawn even for large-scale networks under
low precision.

\section{Experimental Results on Neural Networks}
\label{sec:expe-neural-networks}
In this section we provide numerical experiments to illustrate the results of sections~\ref{sec:true-expected-value} and \ref{sec:variance}.

The experimental setup follows the one used in subsection~\ref{sec:expe-inner-product}.
To evaluate the neural network using stochastic rounding, we reproduce the inference phase using the ChopBLAS~\cite{ChopBLAS} library to implement the matrix-vector products. Note that we modified the CHGEMV function that performs a matrix-vector product so that it supports non-square matrices.

\subsection{Experiments on Randomly Generated Neural Networks}
In this subsection we use randomly generated neural networks to illustrate Theorems~\ref{theorem:true-result} and \ref{theorem:std-full-nn} for varying sizes of layers, number of layers, and distribution of parameters. We focus on Gaussian $\mathcal{N}(0,1)$ and uniform $\mathcal{U}(0,1)$ distributions. Indeed, many initializations have this form, 
and trained values often have a similar 
distribution~\cite{pmlr-v9-glorot10a,7410480}. 

\begin{figure}[htbp]
\centering
    \includegraphics[width=0.45\textwidth]{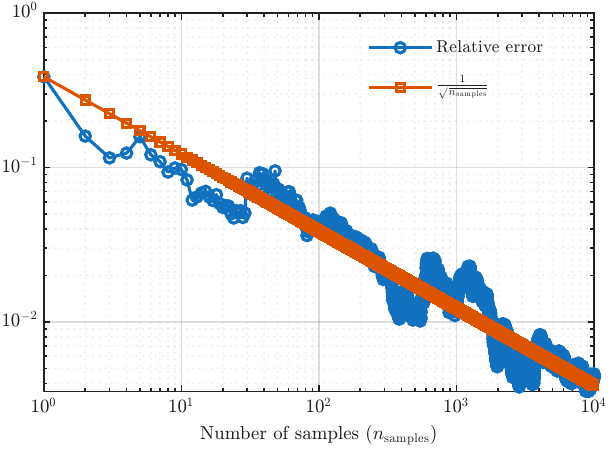}
    \includegraphics[width=0.45\textwidth]{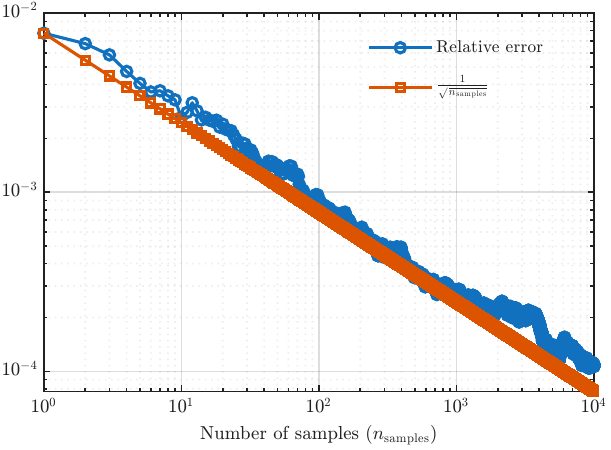}
\centering
\caption{Half precision computation. Relative error between the computed expected value and the true output of a two layer randomly generated ReLU neural network depending on the number of samples. Parameters and inputs taken from a Gaussian $\mathcal{N}(0,1)$ on the left and uniform $\mathcal{U}(0,1)$ on the right.}
\label{fig:untrained_expected_value_fp16}
\end{figure}

\begin{figure}[htbp]
\centering
    \includegraphics[width=0.45\textwidth]{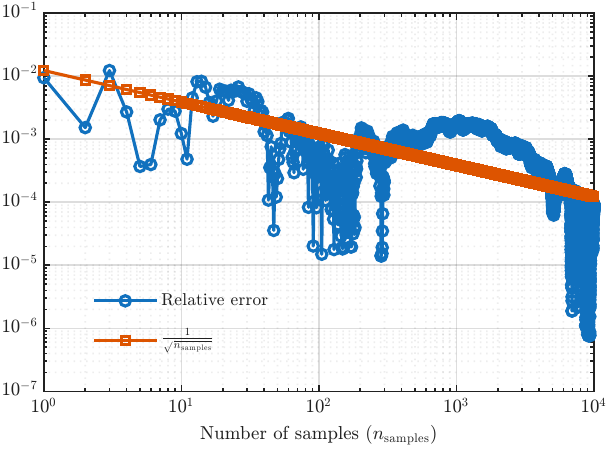}
    \includegraphics[width=0.45\textwidth]{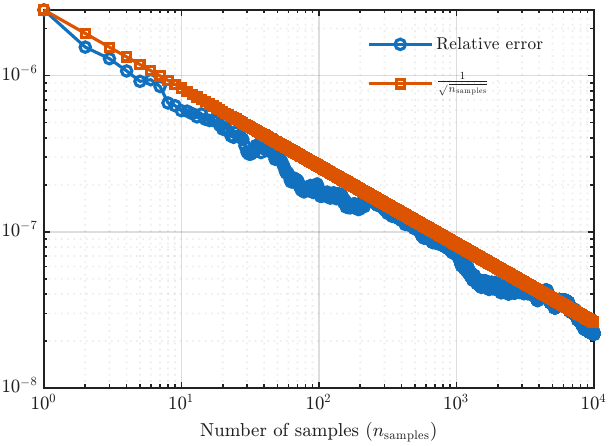}
\centering
\caption{Single precision computation. Relative error between the computed expected value and the true output of a two layer  randomly generated ReLU neural network depending on the number of samples. Parameters and inputs taken from a Gaussian $\mathcal{N}(0,1)$ on the left and uniform $\mathcal{U}(0,1)$ on the right.}
\label{fig:untrained_expected_value_fp32}
\end{figure}

\begin{figure}[htbp]
\centering
    \includegraphics[width=0.45\textwidth]{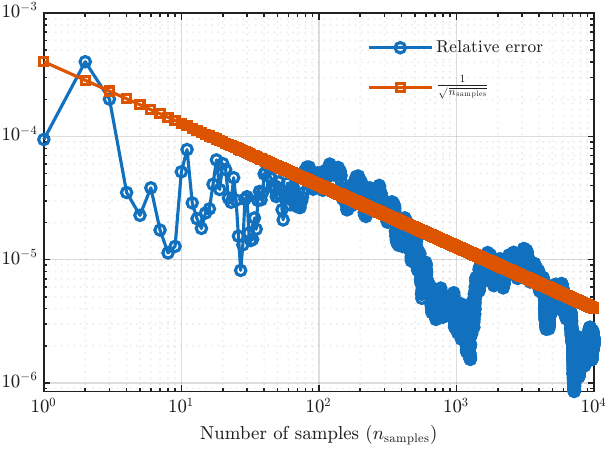}
    \includegraphics[width=0.45\textwidth]{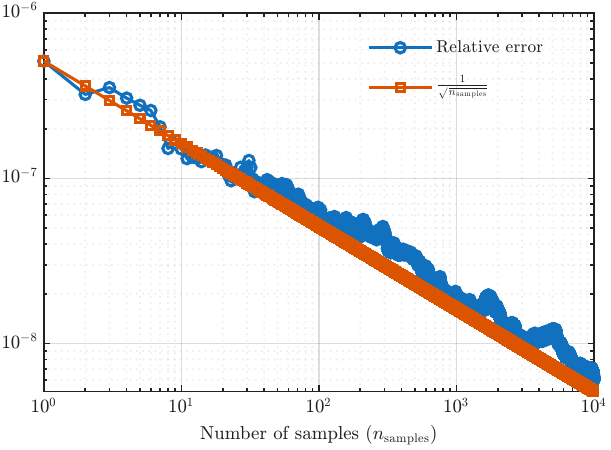}
\centering
\caption{Single precision computation. Relative error between the computed expected value and the true output of a $20$ layer randomly generated ReLU neural network depending on the number of samples. Parameters and inputs taken from a Gaussian $\mathcal{N}(0,1)$ on the left and uniform $\mathcal{U}(0,1)$ on the right.}
\label{fig:untrained_number_expected_value_fp32}
\end{figure}

To illustrate Theorem~\ref{theorem:true-result} we show in Figures~\ref{fig:untrained_expected_value_fp16}, \ref{fig:untrained_expected_value_fp32}, and \ref{fig:untrained_number_expected_value_fp32} the evolution of the relative error between an estimate of $\EE[\widehat{\by}]$, computed in half or single precision as the sample mean over $n_{\mathrm{samples}}$ inferences using stochastic rounding, and $F(\bx)$, the true output of the neural network, computed in double precision.
Here, we vary the number $n_{\mathrm{samples}}$ of repeats for the stochastic rounding inference.
We see in the figures 
 that the relative error decreases to zero as 
$1/\sqrt{n_{\mathrm{samples}}}$, agreeing with the classical sampling error. 

\subsubsection{Experiments on Neural Networks with Increasing Layer Sizes}

\begin{figure}[htbp]
\centering
    \includegraphics[width=0.45\textwidth]{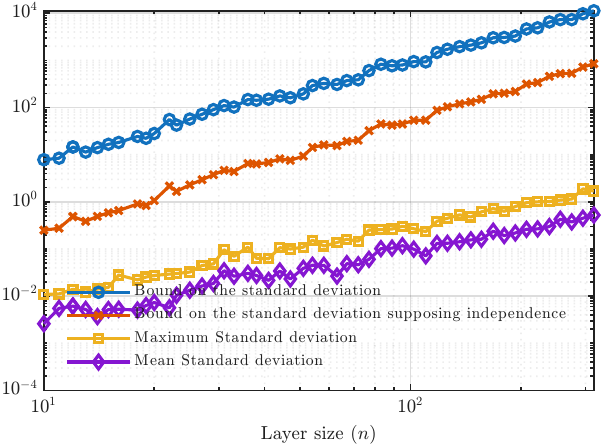}
    \includegraphics[width=0.45\textwidth]{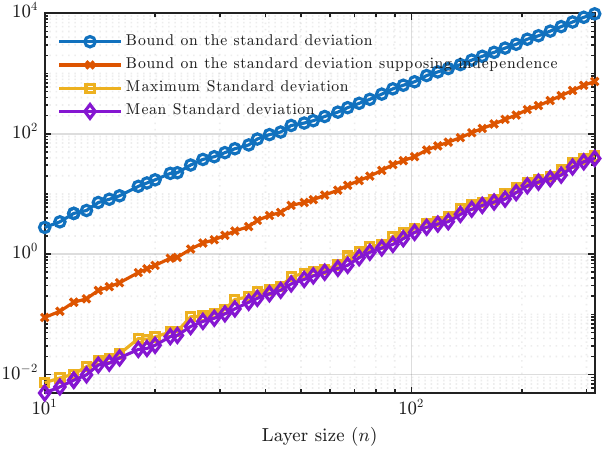}
\centering
\caption{Half precision computation. Standard deviation and the bounds from Theorems~\ref{theorem:std-full-nn}
and \ref{theorem:std-full-nn-independance}, for a two layer randomly generated ReLU neural network of increasing layer size $n$ evaluated under stochastic rounding. Parameters and inputs taken from a Gaussian $\mathcal{N}(0,1)$ on the left and uniform $\mathcal{U}(0,1)$ on the right.
We show the maximum and mean standard deviation over
$n_{\mathrm{samples}} = {10}^4$.
}
\label{fig:untrained_std_fp16}
\end{figure}

\begin{figure}[htbp]
\centering
    \includegraphics[width=0.45\textwidth]{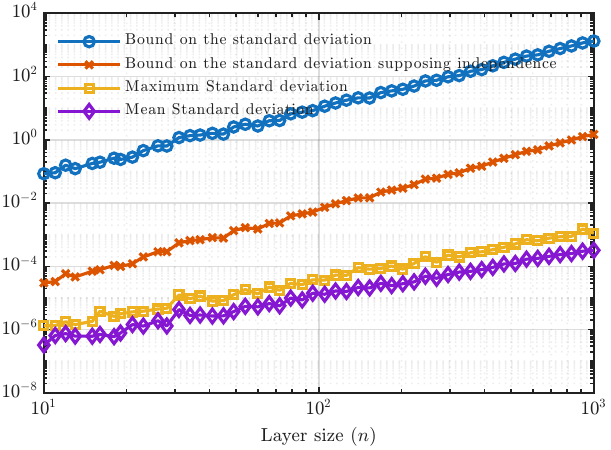}
    \includegraphics[width=0.45\textwidth]{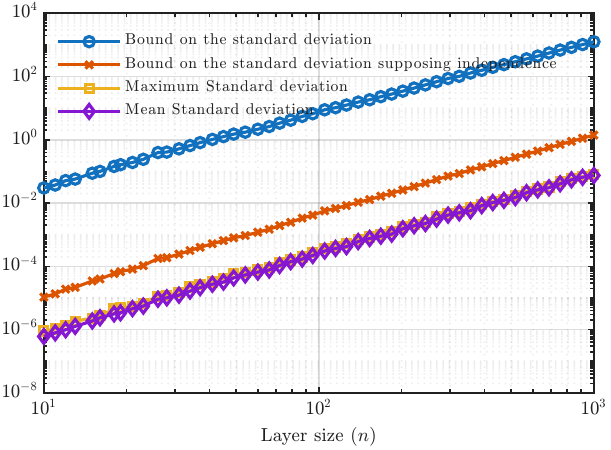}
\centering
\caption{Single precision computation. Standard deviation and the bounds from Theorems~\ref{theorem:std-full-nn}
and \ref{theorem:std-full-nn-independance} for a two layer randomly generated ReLU neural network of increasing layer size $n$ evaluated under stochastic rounding. Parameters and inputs taken from a Gaussian $\mathcal{N}(0,1)$ on the left and uniform $\mathcal{U}(0,1)$ on the right.
We show the maximum and mean standard deviation over
$n_{\mathrm{samples}} = {10}^4$
runs.}
\label{fig:untrained_std_fp32}
\end{figure}

To illustrate Theorems~\ref{theorem:std-full-nn}
and \ref{theorem:std-full-nn-independance}
we show in Figures~\ref{fig:untrained_std_fp16} and \ref{fig:untrained_std_fp32} the evolution of the mean and maximum standard deviation of $\widehat{\by}$, computed in half and single precision respectively, estimated from  $n_{\mathrm{samples}} = 10^4$, and their corresponding theoretical bounds.
Here, we vary the number $n$ of neurons per layer of a two layer ReLU neural network.

We see in Figures~\ref{fig:untrained_std_fp16} and \ref{fig:untrained_std_fp32} that the bound from Theorem~\ref{theorem:std-full-nn} captures the general trend of the standard deviation and is significantly 
higher than the bound from Theorem~\ref{theorem:std-full-nn-independance}, which 
is valid under an extra independence assumption.
As discussed in subsection~\ref{sec:expe-inner-product}, the bounds are slightly more pessimistic when the computations are performed using a zero-mean distribution.

In Theorem~\ref{theorem:true-result} we also obtained a condition on the input and weights of a neural network which ensures that its output under stochastic rounding is true in expectation. This condition is obtained by propagating a safety interval within which the output of each layer must lie when passing through the layers of a neural network. By construction, this condition is pessimistic. However, as mentioned in the remarks after 
Theorem~\ref{theorem:true-result}, it is possible to replace the deterministic $\rho_{n_{\ell-1}}$ in
(\ref{eq:maincond})
by $\widetilde{\rho}_{n_{\ell-1}}$,  
 since stochastic rounding satisfies the probabilistic model of error, as described in~\cite{doi:10.1137/20M1334796}. 
 This provides a condition that is sufficient 
 with high probability. 
 We can also use an even sharper, dimension independent, bound of the form $C \times u$ that is obtained by assuming that the parameters of the neural network are random variables following a mean-zero distribution~\cite{higham_sharper_2020}. As demonstrated in~\cite{Beuzeville2026}, this assumption is often reasonable for state-of-the-art trained neural networks. To check whether these conditions are relevant in practice we ran the inference phase of the neural network over $n_{\mathrm{samples}} = 10^3$ stochastic realisations. We show in Table~\ref{tab:sign_change} whether these conditions
 were always satisfied
 during the inference phase, for two layers, of layer sizes
 $10,20,50,100$, and we also record whether an actual sign change was observed. 
We see that the sufficient condition is useful for smaller sizes of $n = 10$
and
$20$.

\begin{table}[ht]
    \centering
    \caption{Half precision computation. Parameters and inputs taken from a Gaussian $\mathcal{N}(0,1)$.
    The table shows whether a sufficient test for no sign change was passed and (final column)
    whether any sign change was observed.}
    \label{tab:sign_change}
    \begin{tabular}{ccccc}
        \toprule
        Layer size ($n$)& \makecell{Deterministic\\test} &
        \makecell{Probabilistic\\test} &
        \makecell{Sharper probabilistic\\test} &
        \makecell{Actual sign\\change} \\
        \midrule
        10  & \checkmark & \checkmark & \checkmark & No  \\
        20  & \checkmark & \checkmark  & \checkmark    & No  \\
        50  & $\times$ & $\times$    & \checkmark    & No \\
        100 & $\times$    & $\times$    & $\times$    & Yes \\
        \bottomrule
    \end{tabular}
\end{table}


\subsubsection{Experiments on Neural Networks with Increasing Number of Layers}

\begin{figure}[htbp]
\centering
    \includegraphics[width=0.45\textwidth]{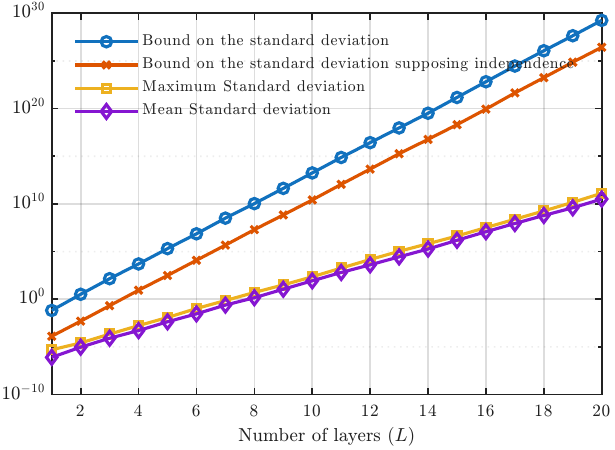}
    \includegraphics[width=0.45\textwidth]{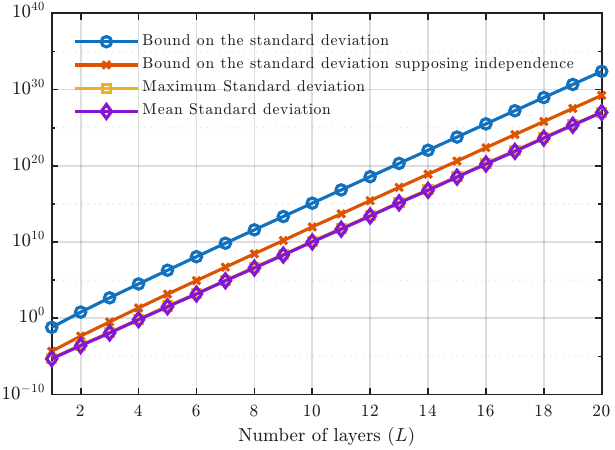}
\centering
\caption{Single precision computation. Standard deviation and its bounds from Theorems~\ref{theorem:std-full-nn} 
and
\ref{theorem:std-full-nn-independance}, for a randomly generated ReLU neural network of increasing number of layers $L$, each of size $n=100$, evaluated under stochastic rounding. Parameters and inputs taken from a Gaussian $\mathcal{N}(0,1)$ on the left and uniform $\mathcal{U}(0,1)$ on the right.}
\label{fig:untrained_number_variance_fp32}
\end{figure}

To further illustrate Theorems~\ref{theorem:std-full-nn} 
and
\ref{theorem:std-full-nn-independance}
we show in Figure~\ref{fig:untrained_number_variance_fp32} the evolution of the mean and maximum standard deviation of $\widehat{\by}$, computed in single precision, estimated from  $n_{\mathrm{samples}} = 10^4$, and their corresponding theoretical bounds.
Here, we vary the total number of layers, $L$, of a ReLU neural network. Each layer is of size $n=100$.

We see in Figure~\ref{fig:untrained_number_variance_fp32} that the bound found in Theorem~\ref{theorem:std-full-nn} captures the general behaviour of the standard deviation. However, again, for the Gaussian distribution, the bounds are more pessimistic. Note that the extreme magnitudes in 
Figure~\ref{fig:untrained_number_variance_fp32}
are caused by the randomness of the neural networks and the large number of layers; however the values remain useful in a relative sense.
For example, 
the output of the final $20$ layer neural network with uniform $\mathcal{U}(0,1)$ parameters is of order $5 \times 10^{33}$, while the maximum bound on the standard deviation is of order $3 \times 10^{32}$ and the maximum standard deviation is of order $2 \times 10^{27}$.

We show in Table~\ref{tab:sign_change_number} if the condition (\ref{eq:maincond}) of Theorem~\ref{theorem:true-result} was satisfied and if we observed a change of sign during an inference phase, as the number of layers is varied each layer being of size $n = 20$.

\begin{table}[ht]
    \centering
    \caption{Half precision computation. Parameters and inputs taken from a Gaussian $\mathcal{N}(0,1)$.  The table shows whether a sufficient test for no sign change was passed and (final column)
    whether any sign change was observed.}
    \label{tab:sign_change_number}
    \begin{tabular}{ccccc}
        \toprule
        Number of layers ($L$)& \makecell{Deterministic\\test} &
        \makecell{Probabilistic\\test} &
        \makecell{Sharper probabilistic\\test} &
        \makecell{Actual sign\\change} \\
        \midrule
        1  & \checkmark & \checkmark & \checkmark & No  \\
        2  & \checkmark & \checkmark  & \checkmark    & No  \\
        3  & \checkmark & \checkmark    & \checkmark    & No \\
        4 & $\times$    & $\times$    & $\times$    & Yes \\
        5 & $\times$    & $\times$    & $\times$    & Yes \\
        \bottomrule
    \end{tabular}
\end{table}

\subsection{Experiments on Trained Neural Networks}
We use the MATLAB Deep Learning Toolbox
to present experiments on neural networks 
during and after training.
The default setup for the training phase is to use IEEE 754 single-precision. 

In contrast to the experiments in subsection~\ref{sec:expe-inner-product},  there is only one source of randomness, arising from stochastic rounding arithmetic. In these experiments, input vectors are arbitrary images from the validation database that are then fixed through the $n_{\mathrm{samples}}$ evaluations of the neural network. The input for the first layer of neural network is therefore deterministic.

We trained a fully connected ReLU neural network, with the architecture described in Table~\ref{tab:fc-archi}, on MNIST
\cite{lecun2010mnist}
with the Adam optimizer~\cite{kingma2015adam} so that it attains approximately $99\%$ accuracy on the validation dataset without overfitting.
(Here, classification was done by 
taking the argmax of
the final linear4-ReLU layer.)
Since the neural network is trained on MNIST, its output vector is of same dimension,
$10$, as the number of classes.
\begin{table}[ht]
  \caption{Neural network architecture detail.}
  \label{tab:fc-archi}
  \centering
  \begin{tabular}{ p{4cm} p{2.5cm}}
    \hline
    \multicolumn{2}{c}{Fully connected model}\\
    \hline
    Layer & Shape \\
    \midrule
     linear1-ReLU  &  $784\times 512$  \\

     linear2-ReLU  &  $512\times 256$ \\

     linear3-ReLU  &  $256 \times 128$  \\

     linear4-ReLU  &  $128 \times10$ \\
        
    \bottomrule
  \end{tabular}
\end{table}

\begin{figure}[htbp]
\centering
    \includegraphics[width=0.45\textwidth]{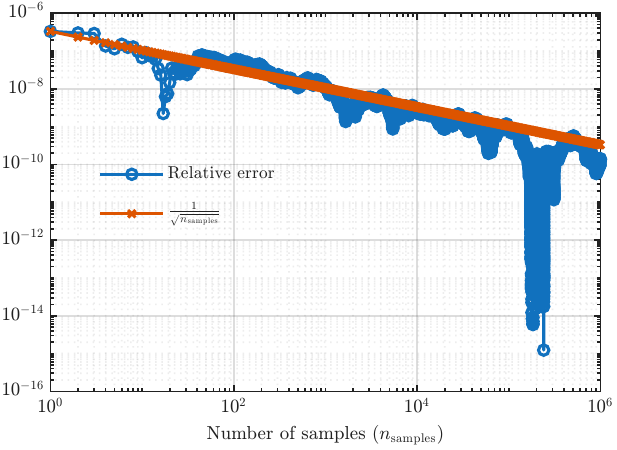}
    \includegraphics[width=0.45\textwidth]{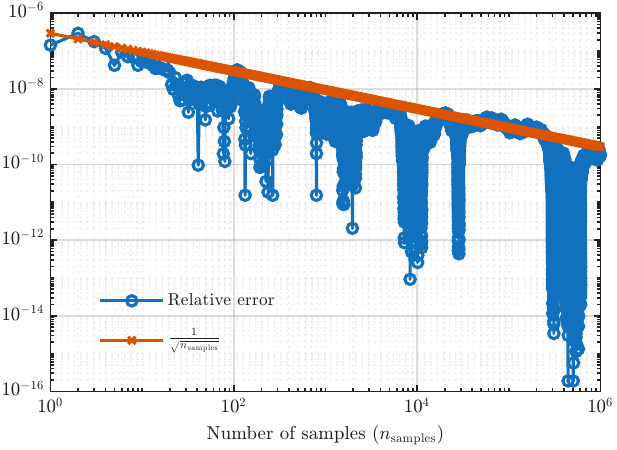}
\centering
\caption{Single precision computation. Relative error between the computed expected value and the true output of a trained ReLU neural network, described in Table~\ref{tab:fc-archi}, depending on the number of samples.
The plots correspond to two randomly chosen images.
}
\label{fig:nn-expectation}
\end{figure}

To illustrate Theorem~\ref{theorem:true-result} we show the evolution of the maximum componentwise relative error between the value of $\EE[\widehat{\by}]$,  estimated by taking the mean over $n_{\mathrm{samples}}$, and 
a  double precision evaluation of 
$F(\bx)$, the true output of the neural network. 
For two randomly chosen images, 
we show in Figure~\ref{fig:nn-expectation} how this error evolves as the number of samples increases. 

The sufficiency condition 
(\ref{eq:maincond}) in 
Theorem~\ref{theorem:true-result} was satisfied using the probabilistic and sharper versions of the bound while the deterministic condition was not. Over $n_{\mathrm{samples}} = 10^6$ no change of sign occurred through the neural network inference phase.
We see in Figure~\ref{fig:nn-expectation} that the relative error generally decreases to zero as $1/\sqrt{n_{\mathrm{samples}}}$, agreeing with the classical sampling error. Moreover it is also of interest to note that the relative error still decreases after reaching single precision unit roundoff under stochastic rounding, $2u \approx 1.19 \times 10^{-7}$, which is also in agreement with Theorem~\ref{theorem:true-result} that states that the expected value matches the true result.

We show in Table~\ref{tab:flags} the number of times the condition (\ref{eq:maincond}) in  Theorem~\ref{theorem:true-result} was breached over $100$ randomly chosen images and the actual number of times we recorded at least one change of sign during an inference phase,  depending on the precision used.
Here we ran the inference phase of the trained neural network over $n_{\mathrm{samples}} = 10^3$ stochastic realisations on $100$ randomly chosen images of the validation dataset.

\begin{table}[ht]
  \caption{
   Over $100$ different images and 
   $10^3$ stochastic realisations, we compare the frequency with which the sufficiency
   condition (\ref{eq:maincond}) led to at least one sign-change warning (denoted ``flag'') and 
   the frequency with which at least one sign change was observed.
  }
  \label{tab:flags}
  \centering
  \begin{tabular}{ccccc}
    \hline
    Precision & 
        \makecell{Actual sign\\change} & \makecell{Deterministic\\ test flag} &
        \makecell{Probabilistic\\test flag} &
        \makecell{Sharper probabilistic\\test flag} \\
    \midrule
    FP32& 0\% & 10\% & 0\% & 0\%\\
    FP16 & 100\%  & 100\%  & 100\% & 100\% \\
    BF16& 100\%  & 100\%  & 100\% & 100\% \\
    \bottomrule
  \end{tabular}
\end{table}
Table~\ref{tab:flags} shows that in single precision, the precision used in training, 
there were no changes of sign during all the inferences run over all images. By contrast, when the inference phase is performed using half precision, lower than the precision used for training, we observed changes of sign for every image that we tested. In that case the condition of Theorem~\ref{theorem:true-result} successfully flags that changes of sign can occur, even when using the most optimistic bound version.

\begin{figure}[htbp]
\centering
    \includegraphics[width=0.45\textwidth]{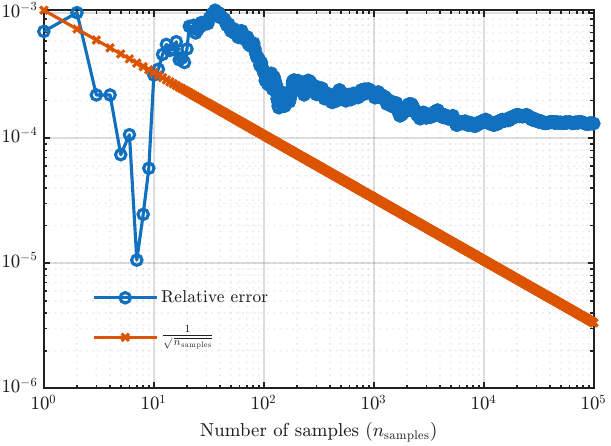}
    \includegraphics[width=0.45\textwidth]{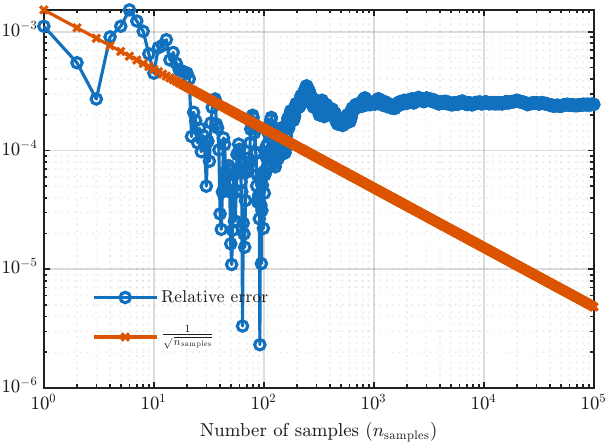}
\centering
\caption{Half precision computation on two randomly chosen images. Relative error between the computed sample average and the true output of a trained ReLU neural network, described in Table~\ref{tab:fc-archi}, depending on the number of samples.}
\label{fig:nn-expectation-fp16}
\end{figure}

\begin{figure}[htbp]
\centering
    \includegraphics[width=0.45\textwidth]{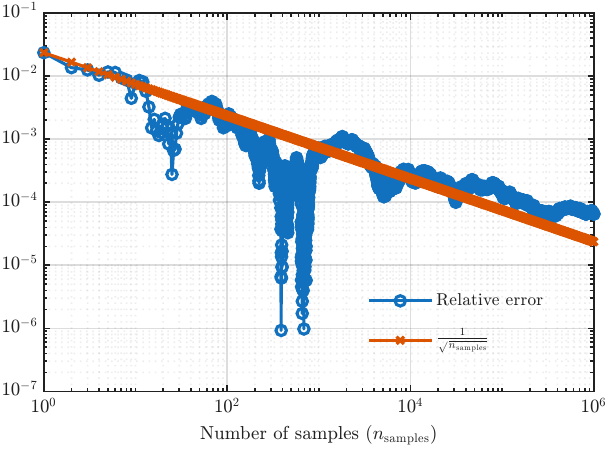}
    \includegraphics[width=0.45\textwidth]{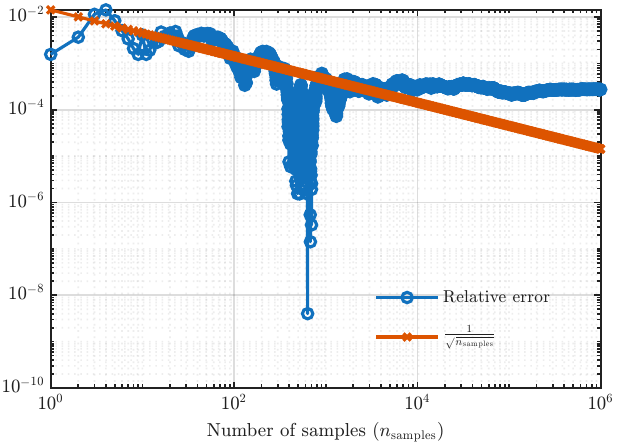}
\centering
\caption{Bfloat16 computation on two randomly chosen images. Relative error between the computed sample average and the true output of a trained ReLU neural network, described in Table~\ref{tab:fc-archi}, depending on the number of samples.}
\label{fig:nn-expectation-bf16}
\end{figure}

To further illustrate Theorem~\ref{theorem:true-result} and in order to observe the impact of  changes of sign we show in Figures~\ref{fig:nn-expectation-fp16} and \ref{fig:nn-expectation-bf16} the evolution of the relative error between an estimate of $\EE[\widehat{\by}]$, computed in half and bfloat16 precision respectively, estimated by taking the mean over $n_{\mathrm{samples}}$, and $F(\bx)$, computed in double precision. Here, we vary the number $n_{\mathrm{samples}}$ of repeats for the stochastic rounding inference. In this case, condition (\ref{eq:maincond}) of Theorem~\ref{theorem:true-result} was not satisfied and changes of sign occurred through the neural network inference phase. 
For example, in half and bfloat16 precision, the average number of changes of sign which occurred for an inference run was of order $10$ and $3$, respectively, over the $906$ output components of the four layers.

These figures illustrate the behaviour of a low precision neural network when changes of signs are occurring; 
that is, when 
$\overline{W^{[\ell]} \widehat{\ba}^{[\ell-1]}(\bx)}$
is not one-signed. Here, 
the relative error does not decrease to zero as $1/\sqrt{n_{\mathrm{samples}}}$; instead, it settles at a value consistent with the 
relevant unit roundoff.
It is interesting to point out that, even if Theorem~\ref{theorem:true-result} cannot be applied in this case, given that stochastic rounding satisfies the standard Model~\ref{model:model-aritm} for floating-point computations and the probabilistic model of rounding error given in Property~\ref{model:prob-theo}, we can still apply the analysis of~\cite{Beuzeville2026}, which leads to a final error that typically is of same order as the unit roundoff.
The main difference between Figure~\ref{fig:nn-expectation-fp16} and Figure~\ref{fig:nn-expectation-bf16} is that using half precision leads the expected value to converge faster to the true result of the neural network. This 
may be explained by the fact that half precision uses more bits to maintain higher precision during computations, while bfloat16 uses more bits to get a wider range of representable numbers at the expense of precision.

\begin{figure}[htbp]
\centering
    \includegraphics[width=0.8\textwidth]{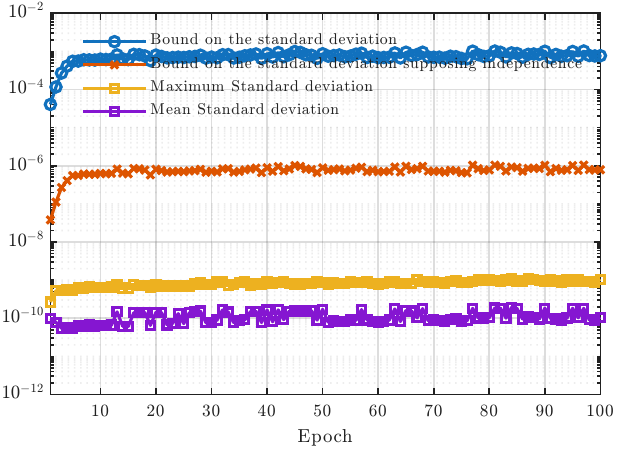}
\centering
\caption{Single precision computation. Standard deviation and its bounds from 
Theorem~\ref{theorem:std-full-nn}, for a ReLU neural network, described in Table~\ref{tab:fc-archi}, during training evaluated under stochastic rounding.}
\label{fig:nn-variance}
\end{figure}

In Figure~\ref{fig:nn-variance} we show the evolution of the mean and maximum standard deviation of the output of neural network, evaluated using stochastic rounding
as training progresses, and its associated bounds 
from Theorem~\ref{theorem:std-full-nn}.
We see that the theorem captures the main trend.

\section{Conclusion}
This work was motivated by the issue that, to the best of our knowledge,
there was no theoretical justification for the use of low precision arithmetic in very large scale neural network 
computations.
Current worst case or probabilistic 
floating point error analysis produces bounds that are too large to be useful in extreme cases (for example, when ${10}^{12}$ floating point operations are performed, each to 
three decimal digits of accuracy).

We therefore proposed a new framework that allows for positive results; use stochastic rounding and study the output in expectation.
Building on existing theory from numerical linear algebra, we showed that under reasonable,
testable, conditions
a neural network based on ReLU activations can 
be exact in this sense. 
We also derived bounds on the standard deviation of the error, in order to understand how much a typical computation may vary from this mean.


To obtain these results we first extended 
existing results 
on stochastic rounding 
to the 
case where an input is a random variable.
 These extensions allowed us to 
 study the propagation of floating point errors through network layers.
 They may also be useful in the study of other 
 applications, including randomized linear algebra algorithms.


Our theoretical results were supported by 
numerical experiments.
These included tests 
 on untrained, random neural networks with increasing sizes and number of layers to 
 illustrate our results across a range of weight distributions and scales. 
 We also used trained neural networks in order to check the applicability of our theoretical findings in realistic scenarios where the neural network parameters have been optimized. 


Our results made use of two key properties of the ReLU activation function: it can be evaluated exactly in floating point and it is piecewise linear. This allowed us to pass the expectation operator through ReLU, provided the floating point errors did not move the computation 
across the origin into a different linear piece.
We derived the condition (\ref{eq:maincond}) in 
Theorem~\ref{theorem:true-result} which ensures that such a change of sign will not occur.

Feedforward ReLU layers remain fundamental components of modern 
artificial intelligence systems.
In particular, models based on the Transformer architecture incorporate feedforward blocks in every layer, and it has recently been shown that using stochastic rounding in these blocks can be beneficial at low precision~\cite{chatelain2026stochasticroundinglowprecisiontransformer}.
It would, of course,   
be interesting to extend our analysis to cover the full computational pipeline in such settings.
However, the introduction of more general nonlinearities would inevitably introduce some bias into the floating point errors. 
One possible approach would be to 
study the 
use of 
mixed precision computations \cite{Riccietti2026}
in this new context, 
with relevant
subtasks, perhaps chosen adaptively, performed in higher precision,
 in order to control the bias.

 We also note that for the experiments in 
 Table~\ref{tab:flags}, the networks tested at lower precision (FP16 and BF16) were trained in the higher precision (FP32). It would 
 be of interest to examine whether training at the lower precision,
 or using more sophisticated quantization-aware training techniques~\cite{Jacob2018QAT}, 
 produces improved results.
 We would expect the number of sign change occurrences to reduce in these cases. 
 More generally, there may be further benefit from 
 incorporating a condition such as (\ref{eq:maincond})
 of Theorem~\ref{theorem:true-result}
 into the training phase, to produce a network with lower bias.
 
\section*{Acknowledgements}
TB and DJH were
supported  
 by the European Union (Advanced Grant ``Numerical
Analysis for Stable AI'' 101198795 from the European Research Council).
 Views and opinions expressed are however those of the author(s) only and do not necessarily reflect those of the European Union or the European Research Council. Neither the European Union nor the granting authority can be held responsible for them.
\appendix
\section{Standard Deviation Bound Assuming Independence Between Input and Stochastic Rounding Errors}
In section~\ref{sec:variance}, we showed how to  obtain a bound on the standard deviation of the output of an artificial neural network. That section built on Theorem~\ref{theorem:std-dev-inner}, where we obtained a bound on the standard deviation for an inner product under stochastic rounding involving a random vector. 
In this section we follow the arguments in section~\ref{sec:variance} with the additional assumption that the input data and the rounding errors produced are independent.
We are not aware of any rigorous argument to support 
this assumption in our neural network context, where the input data arises from stochastic computation at previous layers.  
However, we believe that this additional assumption is 
not unrealistic, and it leads to a simplified analysis. We saw in 
subsection~\ref{sec:expe-inner-product}
and section~\ref{sec:expe-neural-networks}
that the resulting bounds are also 
informative.

As in section~\ref{sec:variance}, we will use induction.
In subsection~\ref{section:std_inner_inde} we simplify the analysis in Theorem~\ref{theorem:std-dev-inner} under the extra 
independence assumption.
We then build on this to obtain the induction step in subsection~\ref{section:std_inde_layers}, and the general bound in subsection~\ref{section:general_bound_std_inde}.
 
\subsection{Standard Deviation Bound for an Inner Product}
\label{section:std_inner_inde}
\begin{theorem}[Standard deviation of an inner product with random variable]
\label{lemma:variance-inde}
 Let $\bx$ be a discrete vector-valued random variable with bounded support.
 Let 
   $
    \widehat{y} = \overline{\ba^T\bx},
    $
    where 
  $\ba$ is deterministic.
  Suppose that $\bx$ is independent of the
  rounding errors that arise under the stochastic rounding.
    Then
\begin{equation*}
\sigma(\widehat{y}) \leq \abs{\ba}^T\big(\sigma(\bx) + \widetilde{\gamma}_n(u)(\sigma(\bx) + \abs{\mu_\bx}) \big).
\end{equation*}
\end{theorem}
\begin{proof}
Since 
$\sigma(f + g) \leq \sigma(f) + \sigma(g)$, 
it follows from (\ref{eq:yhat}) and (\ref{eq:psialtdef}) that 
$$
\VV(\widehat{y}) \leq \left(\sum_{i=1}^{n} \sigma (a_i x_i \psi_i)\right)^2 = \left(\sum_{i=1}^{n}\abs{a_i} \sqrt{\VV (x_i \psi_i)}\right)^2.
$$
Since $\bx$ is independent of the $\psi_i$, 
 we have the following formula for the variance of the product of $x_i$ and $\psi_i$:
\begin{equation*}
\begin{split}
    \VV(x_i \psi_i) &= \VV(x_i)\VV(\psi_i) + \VV(x_i)\EE(\psi_i)^2 + \VV(\psi_i)\EE(x_i)^2.
\end{split}
\end{equation*}
This gives 
$$
\sigma(\widehat{y}) \leq \sum_{i=1}^{n} \abs{a_i}\sqrt{\VV(x_i)\VV(\psi_i) + \VV(x_i)\EE(\psi_i)^2 + \VV(\psi_i)\EE(x_i)^2}.
$$
Using the result in Lemma~\ref{lemma:expectation-product-rouding} 
and the bound in \cite[Lemma~3.1]{doi:10.1137/22M1510819} we can write
$$
\sigma(\widehat{y}) \leq \sum_{i=1}^{n} \abs{a_i}\sqrt{\VV(x_i)\gamma_{n}(u^2) + \VV(x_i) + \gamma_{n}(u^2)\mu_{\bx_i}^2}
$$
which then leads to
$$
\sigma(\widehat{y}) \leq \widetilde{\gamma}_n(u)\sum_{i=1}^{n} \abs{a_i}\sigma(x_i) + \sum_{i=1}^{n} \abs{a_i} \sigma(x_i) + \widetilde{\gamma}_n(u) \sum_{i=1}^{n} \abs{a_i}\abs{\mu_{\bx_i}},
$$
and the result follows.
\end{proof}

Note that this result has two main components.
The term
$
 \abs{\ba}^T\widetilde{\gamma}_n(u) \abs{\mu_{\bx}}
$
matches the bound in Theorem~\ref{theorem:elarar} when $\bx$ is deterministic, and the term
$
\abs{\ba}^T\sigma(\bx) (1 + \widetilde{\gamma}_n(u))
$
accounts for the propagation of the standard deviation of $\bx$ through the computation.

\subsection{Standard Deviation Through Layers}
\label{section:std_inde_layers}
In this subsection, we follow the evolution of the standard deviation through the layers of a neural network.

\begin{lemma}[Standard deviation evolution through layers]
\label{lemma:std-inde}
Recall that $\ba^{[\ell]}(\bx) = \relu \left( W^{[\ell]} \ba^{[\ell-1]}(\bx) \right)$ denotes the output of the $\ell$-th layer of a neural network, and $\widehat{\ba}^{[\ell]}(\bx) = \overline{\relu \left( W^{[\ell]} \widehat{\ba}^{[\ell-1]}(\bx) \right)}$ its associated stochastic rounding evaluation. Under the assumption that the preactivation output of layers $1,\ldots,\ell$ is a one-signed random vector of the same sign as the true preactivation output, and if the stochastic rounding errors for this layer are independent of
$\widehat{\ba}^{[\ell-1]}(\bx)$,
then 
\begin{equation}
\label{eq:var_inde_layers}
    \sigma(\widehat{\ba}^{[\ell]}(\bx)) \leq \mathbbm{1}_{\{W^{[\ell]}\ba^{[\ell-1]} \succ 0\}}\abs{W^{[\ell]}} \left(\widetilde{\gamma}_{n_{\ell-1}}(u)\abs{\ba^{[\ell-1]}(\bx)}
    + \sigma(\widehat{\ba}^{[\ell-1]}(\bx))( 1 + \widetilde{\gamma}_{n_{\ell-1}}(u))\right).
\end{equation}
\end{lemma}
\begin{proof}
Since each component of $\overline{W^{[\ell]} \widehat{\ba}^{[\ell-1]}(\bx)}$ is a one-signed random variable almost surely we can use (\ref{eq:variance-relu-final}) to get
$
     \VV(\widehat{\ba}^{[\ell]}(\bx)) = \mathbbm{1}_{\{W^{[\ell]}\ba^{[\ell-1]} \succ 0\}} \VV(\overline{W^{[\ell]} \widehat{\ba}^{[\ell-1]}(\bx)})
$.
Using Theorem~\ref{lemma:variance-inde}, and by the remark following Theorem~\ref{theorem:true-result}, we know that
\begin{equation*}
\sigma(\overline{  W^{[\ell]} \widehat{\ba}^{[\ell-1]}(\bx)}) \leq \abs{W^{[\ell]}}\left(\widetilde{\gamma}_{n_{\ell-1}}(u) \abs{\ba^{[\ell-1]}(\bx)}
    + \sigma(\widehat{\ba}^{[\ell-1]}(\bx))( 1 + \widetilde{\gamma}_{n_{\ell-1}}(u))\right),
\end{equation*}
which leads to~\eqref{eq:var_inde_layers}.
\end{proof}
This result reflects the combination of Theorem~\ref{lemma:variance-inde}, which explains how the standard deviation is impacted when a random variable vector is multiplied by a deterministic matrix under stochastic rounding, and subsection~\ref{sec:variance-relu}, which explains how ReLU then affects the resulting standard deviation.

\subsection{Standard Deviation of an Artificial Neural Network Evaluated Under Stochastic Arithmetic}
\label{section:general_bound_std_inde}
In this subsection, we combine Lemma~\ref{lemma:init-variance} and Lemma~\ref{lemma:std-inde} to provide a bound on the standard deviation of the output of an artificial neural network evaluated under stochastic arithmetic.

\begin{theorem}[Standard deviation of the output of an artificial neural network]
\label{theorem:std-full-nn-independance}
Consider a neural network of the 
form~(\ref{eq:nnb1})--(\ref{eq:nnbell}).
Let $\widehat{\by}$ denote the computed result with stochastic rounding. Under the assumption that the preactivation output of each layer is a one-signed random vector of same sign as the true preactivation output, 
and that the stochastic  
rounding errors for each layer are independent of the 
output from the previous layer,
we have the following bound for the standard deviation of the final output of the neural network
\begin{equation}
\label{eq:ineq-var-inde}
\begin{split}
\sigma(\widehat{\by}) \leq \sum_{\ell = 1}^L \left( \prod_{i=\ell}^L \mathbbm{1}_{\{W^{[i]}\ba^{[i-1]} \succ 0\}} \abs{W^{[i]}} \right) \widetilde{\gamma}_{n_{\ell-1}}(u) \abs{\ba^{[\ell-1]}(\bx)} + \bigO(u^2).
\end{split}
\end{equation}
\end{theorem}

\begin{proof}
We will use induction over the total number of layers, $L$.
The inequality is true for $L = 1$, as seen in Lemma~\ref{lemma:init-variance}.
Suppose that (\ref{eq:ineq-var-inde}) 
is true when the number of layers is $L$.
We know from Lemma~\ref{lemma:std-inde} that 
\begin{equation*}
\sigma(\widehat{\ba}^{[L+1]}(\bx)) \leq \mathbbm{1}_{\{W^{[L+1]}\ba^{[L]} \succ 0\}}\abs{W^{[L+1]}} \left( \widetilde{\gamma}_{n_{L}}(u) \abs{\ba^{[L]}(\bx)}
    + \sigma(\widehat{\ba}^{[L]}(\bx))( 1 + \widetilde{\gamma}_{n_{L}}(u))\right).
\end{equation*}
Since~\eqref{eq:ineq-var-inde} is true for $L$ then 
\begin{equation*}
\begin{split}
 \widetilde{\gamma}_{n_{L}}(u)\sigma(\widehat{\ba}^{[L]}(\bx)) &\leq   \sum_{\ell = 1}^L \left( \prod_{i=\ell}^L  \mathbbm{1}_{\{W^{[i]}\ba^{[i-1]} \succ 0\}} \abs{W^{[i]}} \right) \widetilde{\gamma}_{n_{L}}(u)\widetilde{\gamma}_{n_{\ell-1}}(u) \abs{\ba^{[\ell-1]}(\bx)}\\ 
 & +\widetilde{\gamma}_{n_{L}}(u) \bigO(u^2).
\end{split}
\end{equation*}
Since $L$ and each $n_i$ for $i \in [1,L]$ are fixed, and since $\widetilde{\gamma}_{n_{i}} = \sqrt{n_i}u + \bigO(u^2)$, we have 
\begin{equation*}
\begin{split}
 \widetilde{\gamma}_{n_{L}}(u)\sigma(\widehat{\ba}^{[L]}(\bx)) = \bigO(u^2).
\end{split}
\end{equation*}
Therefore we can write
\begin{equation*}
\sigma(\widehat{\ba}^{[L+1]}(\bx)) \leq \mathbbm{1}_{\{W^{[L+1]}\ba^{[L]} \succ 0\}}\abs{W^{[L+1]}} \left( \widetilde{\gamma}_{n_{L}}(u) \abs{\ba^{[L]}(\bx)}
    + \sigma(\widehat{\ba}^{[L]}(\bx))\right) + \bigO(u^2).
\end{equation*}
We then use~\eqref{eq:ineq-var-inde} to get a bound on $\sigma(\widehat{\ba}^{[L]}(\bx))$, which leads to
\begin{equation*}
\begin{split}
    \sigma(\widehat{\ba}^{[L+1]}(\bx)) &\leq \mathbbm{1}_{\{W^{[L+1]}\ba^{[L]} \succ 0\}}\abs{W^{[L+1]}} \widetilde{\gamma}_{n_{L}}(u) \abs{\ba^{[L]}(\bx)}
    + \\
    \mathbbm{1}_{\{W^{[L+1]}\ba^{[L]} \succ 0\}}\abs{W^{[L+1]}} &\sum_{\ell = 1}^L \left( \prod_{i=\ell}^L  \mathbbm{1}_{\{W^{[i]}\ba^{[i-1]}\succ 0\}} \abs{W^{[i]}} \right) \widetilde{\gamma}_{n_{\ell-1}}(u) \abs{\ba^{[\ell-1]}(\bx)} + \bigO(u^2).
\end{split}
\end{equation*}
We may incorporate
$\mathbbm{1}_{\{W^{[L+1]}\ba^{[L]} \succ 0\}}\abs{W^{[L+1]}}$ into the product term to obtain 
\begin{equation*}
\begin{split}
    \sigma(\widehat{\ba}^{[L+1]}(\bx)) &\leq \mathbbm{1}_{\{W^{[L+1]}\ba^{[L]} \succ 0\}}\abs{W^{[L+1]}}\widetilde{\gamma}_{n_{L}}(u) \abs{\ba^{[L]}(\bx)}
    + \\
    &\sum_{\ell = 1}^L \left( \prod_{i=\ell}^{L+1}  \mathbbm{1}_{\{W^{[i]}\ba^{[i-1]}\succ 0\}} \abs{W^{[i]}} \right) \widetilde{\gamma}_{n_{\ell-1}}(u) \abs{\ba^{[\ell-1]}(\bx)} + \bigO(u^2).
\end{split}
\end{equation*}
Since $\mathbbm{1}_{\{W^{[L+1]}\ba^{[L]} \succ 0\}}\abs{W^{[L+1]}}\widetilde{\gamma}_{n_{L}}(u) \abs{\ba^{[L]}(\bx)}$ is the $L+1$-th term of the remaining sum, we then have
\begin{equation*}
\begin{split}
    \sigma(\widehat{\ba}^{[L+1]}(\bx)) &\leq \sum_{\ell = 1}^{L+1} \left( \prod_{i=\ell}^{L+1}  \mathbbm{1}_{\{W^{[i]}\ba^{[i-1]}\succ 0\}} \abs{W^{[i]}} \right) \widetilde{\gamma}_{n_{\ell-1}}(u) \abs{\ba^{[\ell-1]}(\bx)} + \bigO(u^2).
\end{split}
\end{equation*}
\end{proof}

This bound is similar in spirit to the one we obtained in Theorem~\ref{theorem:std-full-nn}, but instead of scaling with the fourth root of the number of neurons of every layer multiplied by the square root of the unit roundoff $u$ it scales with the square root of the number of neurons of every layer multiplied by the unit roundoff $u$.

\bibliography{biblio}
\bibliographystyle{siam}

\end{document}